\documentclass[onefignum,onetabnum]{siamonline220329}

\usepackage{amsfonts}
\usepackage{amssymb}
\usepackage{amsmath}
\usepackage{hyperref}

\usepackage{etoolbox}
\makeatletter
\patchcmd{\@thm}
  {\refstepcounter[#1]{#2}}
  {\crefalias{#2}{#1}\refstepcounter{#2}}
  {}
  {\PackageError{fdroms}{Unable to patch theorem cross-references}{}}
\makeatother

\usepackage{booktabs} 
\usepackage{caption} 
\usepackage{subcaption} 
\usepackage{graphicx}
\usepackage{pgfplots}
\usepackage[all]{nowidow}
\usepackage[utf8]{inputenc}
\usepackage{tikz}
\usetikzlibrary{er,positioning,bayesnet}
\usepackage{multicol}
\usepackage{algpseudocode,algorithm,algorithmicx}

\usepackage{epstopdf}
\ifpdf
  \DeclareGraphicsExtensions{.eps,.pdf,.png,.jpg}
\else
  \DeclareGraphicsExtensions{.eps}
\fi

\newsiamremark{remark}{Remark}
\newsiamremark{hypothesis}{Hypothesis}
\crefname{hypothesis}{Hypothesis}{Hypotheses}
\newsiamthm{claim}{Claim}

\newcommand{\R}{\mathbb{R}}

\newcommand{\C}{\mathbb{C}}

\newcommand{\bd}{\partial}

\newcommand{\bm}{\mathbf{m}}
\newcommand{\bff}{\mathbf{f}}
\newcommand{\bx}{\mathbf{x}}

\newcommand{\bn}{\mathbf{n}}
\newcommand{\bM}{\mathbf{M}}
\newcommand{\bS}{\mathbf{S}}
\newcommand{\bB}{\mathbf{B}}
\newcommand{\cD}{\mathcal{D}}
\newcommand{\bs}{\mathbf{s}}
\newcommand{\bb}{\mathbf{b}}
\newcommand{\bc}{\mathbf{c}}

\newcommand{\bI}{\mathbf{I}}

\newcommand{\bA}{\mathbf{A}}
\newcommand{\bbeta}{\mathbf{\beta}}
\newcommand{\balpha}{\mathbf{\alpha}}
\newcommand{\bT}{\mathbf{T}}
\newcommand{\bzero}{\mathbf{0}}
\newcommand{\bQ}{\mathbf{Q}}
\newcommand{\bq}{\mathbf{q}}
\newcommand{\bu}{\mathbf{u}}
\newcommand{\bv}{\mathbf{v}}

\newcommand{\tbd}{\widetilde{\mathbf{d}}}

\newcommand{\cS}{\mathcal{S}}
\newcommand{\cM}{\mathcal{M}}
\newcommand{\cB}{\mathcal{B}}

\headers{ROM based iterative Lippmann--Schwinger inversion}{A. Tataris, A.V. Mamonov, H. Haddar, R. Remis}

\title{Inverse Schrödinger scattering via data driven reduced order modeling and iterative Lippmann–Schwinger linearization
\thanks{Submitted to SIIMS.
\funding{A.V. Mamonov was supported in part by the U.S. National Science
Foundation under award DMS-2309197. This material is based upon research supported in part
by the U.S. Office of Naval Research under award number N00014-26-1-2023 to A.V. Mamonov.}}}

\author{Andreas Tataris\thanks{Inria, ENSTA, UMA, Institut Polytechnique de Paris, Paris, France 
  (\email{Andreas.Tataris@inria.fr}).}
  \and Alexander V. Mamonov\thanks{Department of Mathematics, University of Houston, Houston, TX, USA.}
\and Houssem Haddar
\thanks{Inria, ENSTA, UMA, Institut Polytechnique de Paris, Paris, France}
\and
Rob Remis \thanks{Delft University of Technology, Delft, The Netherlands}
}
\usepackage{amsopn}

\ifpdf
\hypersetup{
  pdftitle={Inverse scattering for Schr\"{o}dinger equation via ROM}{A. Tataris, A.V. Mamonov, H. Haddar,  and Rob Remis},
  pdfauthor={A. Tataris, A.V. Mamonov, H. Haddar,  and Rob Remis}
}
\fi

\begin{document}

\maketitle

\begin{abstract}
In this paper we solve numerically an inverse scattering problem for estimating the scattering potential of a frequency-domain Schrödinger operator via data-driven model order reduction. The reduced order model (ROM) is a Galerkin projection of the PDE operator onto a subspace spanned by its solutions at certain wavenumbers. Provided the measurements are performed at these wavenumbers, the ROM can be constructed in a data-driven manner from measurements on a surface surrounding the domain of interest. After this step, we reconstruct approximations of the internal solutions using the data-driven ROM and background medium information. Subsequently, we solve a Lippmann-Schwinger-type equation where  we replace the unknown original solutions in its kernel with the reconstructed ones to obtain the scattering potential. This step can be repeated a number of times, and thus we update the internal solutions based on the current potential. We show numerically that the proposed method outperforms the iterative Born approximation.
        
\end{abstract}


\section{Introduction \label{sec: intro}}
Inverse scattering problems  appear in many areas of science and engineering where inaccessible media need to be identified using boundary or far-field measurements corresponding to a wave type equation. Applications range from seismic and medical imaging to radar imaging and non-destructive testing. 
One of the aspects that make inverse scattering problems hard to study and to solve numerically is the nonlinear dependence between the data and the unknown quantities.

In this work we consider an inverse problem for the Schrödinger equation with impedance boundary conditions. In particular we try to estimate the scattering potential of the Schrödinger equation using boundary data. 
There are two popular ways of solving such kind of inverse scattering problems. First, the solution of the inverse problem can be approached via nonlinear optimization, see for example \cite{Tataris2025}. Following this approach the inverse problem is solved via minimizing a data based misfit functional, which can be computationally expensive.
An alternative route is to approach the solution of the inverse problem via a linearization type method. 

A particularly popular method is the so-called Born approximation \cite{Colton2019}. The classical Born approximation is based on the Lippmann–Schwinger (LS) integral equation. In short, the LS equation relates scattering data to the unknown scatterer via an integral equation whose kernel is the product of the Green’s function corresponding to the unknown medium and the Green’s function of the background medium. In the case of a scattering problem on a bounded domain, there is a direct analogue of the Lippmann–Schwinger equation, and in that case the kernel of the integral equation involves solutions of the boundary value problem instead of Green’s functions.

The Born approximation is a linearization-type approximation. In particular, the unknown Green’s function or wavefield in the kernel of the integral equation is approximated by the background one. Such a method can work when we are dealing with a low-contrast or low-frequency problem, as the difference between the wavefields corresponding to the inhomogeneous and background parameters becomes relatively small and, subsequently, the nonlinearity of the problem is not high. However, when we are dealing with a high-frequency and/or high-contrast problem, or with complex media where multiple scattering effects are present, the Born approximation can fail.

An alternative to the Born approximation can be found by combining ideas originating from reduced order models (ROMs). The ROM is a Galerkin projection of the underlying PDE onto a space spanned by exact solutions. This Galerkin projection yields ROM stiffness, mass, and boundary matrices. The remarkable property of the ROM is that these matrices can be recovered from boundary data without knowing the internal solutions. The advantages of ROM-based methods have already been observed in the context of waveform inversion, where better-behaved misfit functionals can be defined, see for example \cite{Tataris2025,Borcea2023,Borcea2025,Borcea2020,vanLeeuwen_Tataris2023}. Another approach is to use the data-driven ROM together with background model information and Lanczos orthogonalization to approximate the internal solutions. These approximate solutions can then replace the background ones in the kernel of the Lippmann–Schwinger equation. This approach has previously been used in diffusion problems \cite{Druskin2021} and in one-dimensional inverse scattering \cite{vanLeeuwen_Tataris2023}.

In this work we extend the linearized inversion approach based on Lanczos ROM reconstruction of the internal solutions to numerically solve a multidimensional inverse scattering problem for a Schrödinger operator with impedance boundary conditions. Furthermore, we introduce an iterative method in which the reconstructed potential is used to update the background model and repeat the ROM reconstruction of the internal solutions. To the best of our knowledge, this iterative use of Lanczos ROM internal solution reconstruction within Lippmann–Schwinger inversion has not been considered in previous work. The inversion pipeline proposed within this work is an alternative to the ROM based FWI introduced in \cite{Tataris2025}. In terms of computational efficiency the proposed method is cheaper than PDE constrained optimization since in each step of the iteration, the forward problem is solved once, compared with ROM based FWI that requires both forward and adjoint solves. 
Thus, the proposed framework may offer a computationally cheaper alternative to optimization-based inversion methods.

Our approach is based on a sequence of steps. First, we collect boundary data that allow us to reconstruct the ROM matrices. As these matrices are used as input to the block-Lanczos method, we introduce a regularization of the ROM via  spectral truncation of the ROM mass-matrix to account for noise in the data. Secondly, we use a priori information on the background model together with the regularized data-driven ROM and the block-Lanczos method to approximate the internal solutions. We then substitute these approximate solutions into the kernel of the Lippmann–Schwinger equation to reconstruct the unknown contrast. The reconstructed potential defines the updated background model, and we repeat the internal solution reconstruction and the Lippmann–Schwinger inversion using this new background. We numerically compare the proposed iterative method with the iterative Born approximation and show that it gives more accurate potential reconstructions in the examples considered, using noisy data.

This paper is organized as follows. In Section~\ref{sec: prelims}, we introduce the forward problem, the measurement setup and the inverse problem.
We then derive a Lippmann–Schwinger-type integral equation and recall the Born approximation, before presenting the construction of the data-driven ROM. In Section~\ref{sec: main results}, we present the main results of this work, including the reconstruction of the internal solutions using the regularized ROM and the proposed ROM based iterative  Lippmann-Schwinger inversion method. In Section~\ref{sec: Numerical exp}, we present numerical experiments and compare the proposed method with the iterative Born approximation based on noisy data.
Finally, we conclude the paper with an outlook section.
\section{Preliminaries \label{sec: prelims}}
For the sake of completeness we include an exposition of the forward scattering problem as well as of the measurement setup and the data-driven ROM. We also introduce a Lippmann–Schwinger-type integral equation used for the reconstruction of the potential and present the data-driven ROM construction similarly as in \cite{Druskin2021, vanLeeuwen_Tataris2023}. For the details of the following exposition we refer to \cite{Tataris2025} as the setting is identical.
\subsection{Forward model}
\label{sec:forward}
The governing physics is dictated by the Schrödinger equation on an open and bounded domain $\Omega\subset\R^d, \ d=2,3$, so that  
\begin{equation}
\left[-\Delta+q(\bx)-k^2\right]
u^{(s)}(\bx;k)
=
0,
\qquad
\bx\in\Omega,
\label{eqn:schrodom}
\end{equation}
together with the impedance boundary condition
\begin{equation}
\left[
\bn(\bx)\cdot\nabla-\imath k
\right]
u^{(s)}(\bx;k)
=
p_s(\bx),
\qquad
\bx\in\partial\Omega,
\label{eqn:bc}
\end{equation}
where $k>0$ is the wavenumber and $q\in L^\infty(\Omega)$ the scattering potential which we assume to be real valued. 

Here, $\bn:\partial\Omega\to\R^d$ denotes the outward unit normal to
$\partial\Omega$, and the dot denotes the standard Euclidean inner product.
The impedance condition is a type of a boundary condition that mimics the Sommerfeld's radiation condition, \cite{Colton2019}.
In our formulation we use  sources
\begin{equation}
p_s\in L^{2}(\partial\Omega),
\qquad
s=1,\ldots,m,
\label{eqn:src}
\end{equation}
that are responsible for the excitation of waves, similarly as incident waves. 
For each source $p_s$, we denote the corresponding solution of
\eqref{eqn:schrodom}--\eqref{eqn:bc} by
$u^{(s)}(\bx;k)$, for $s=1,\ldots,m$.

The weak formulation of
\eqref{eqn:schrodom}--\eqref{eqn:bc} is to find
$u^{(s)}(\cdot;k)\in H^1(\Omega)$ such that
\begin{equation}
\int_\Omega
\overline{\nabla u^{(s)}}{\cdot\nabla v}
\,d\bx
+
\int_\Omega
q\overline{u^{(s)}} v
\,d\bx
-
k^2
\int_\Omega
\overline {u^{(s)}} v
\,d\bx
+
\imath k
\int_{\partial\Omega}
\overline{u^{(s)}}v
\,d\Sigma
=
\int_{\partial\Omega}
\overline{p_s} v
\,d\Sigma,
\label{eqn:weaksom}
\end{equation}
for all $v\in H^1(\Omega)$ and $s=1,\ldots,m$.

The following result gives the well-posedness of the forward problem, and its proof is classical and is based on the Lax-Milgram lemma, see for example \cite{Besov2026}.

\begin{theorem}
Let $k\in\R_+:=(0,\infty)$,
$q\in L^\infty(\Omega)$ that is real valued, and
$p_s\in L^{2}(\partial\Omega)$. Then, the variational problem
\eqref{eqn:weaksom} admits a unique weak solution
\begin{equation}
u^{(s)}(\cdot;k)\in H^1(\Omega).
\end{equation}
\label{thm:fwdpde}
\end{theorem}

The ROM construction developed in this work is based on the finite-dimensional projections of these
operators defined below, see Section~\ref{sec:projrom}. The operator form of the forward problem also provides
a convenient way to differentiate the solution wavefield with respect to the wavenumber $k$.
These derivatives are needed in the construction of the ROM from the measured data.

We define the operators
\begin{equation}
\cS,\cM,\cB:H^1(\Omega)\to H^1(\Omega)'.
\label{eqn:op3}
\end{equation}
Let $\langle\cdot,\cdot\rangle_{H^1(\Omega)'}$ denote the duality pairing between
$H^1(\Omega)'$ and $H^1(\Omega)$. For all $f,g\in H^1(\Omega)$, we define
\begin{align}
\left\langle \cS f,g\right\rangle_{H^1(\Omega)'}
&=
\int_\Omega \overline{\nabla f}\cdot\nabla g\,d\bx
+
\int_\Omega q\,\overline{f}g\,d\bx,
\label{eqn:ops}\\
\left\langle \cM f,g\right\rangle_{H^1(\Omega)'}
&=
\int_\Omega \overline{f}g\,d\bx,
\label{eqn:opm}\\
\left\langle \cB f,g\right\rangle_{H^1(\Omega)'}
&=
\int_{\partial\Omega}\overline{f}g\,d\Sigma.
\label{eqn:opb}
\end{align}
For each source $s=1,\ldots,m$, we define the function
\begin{equation}
F^{(s)}:\R_+\times H^1(\Omega)\to H^1(\Omega)'
\end{equation}
by
\begin{equation}
F^{(s)}(k,u)
=
\left(\cS-k^2\cM+\imath k\cB\right)u-P^{(s)},
\qquad
(k,u)\in\R_+\times H^1(\Omega),
\label{eqn:opf}
\end{equation}
where $P^{(s)}\in H^1(\Omega)'$ is defined through
\begin{equation}
\left\langle P^{(s)},g\right\rangle_{H^1(\Omega)'}
=
\int_{\partial\Omega}\overline{p_s}g\,d\Sigma.
\end{equation}
for all $g\in H^1(\Omega)$. 

\begin{remark}
Using \eqref{eqn:ops}--\eqref{eqn:opf}, the weak formulation
\eqref{eqn:weaksom} can be written in operator form as
\begin{equation}
\left(\cS-k^2\cM+\imath k\cB\right)
u^{(s)}(\cdot;k)
=
P^{(s)},
\qquad
s=1,\ldots,m.
\label{eqn:opform}
\end{equation}
\end{remark}

The operator formulation \eqref{eqn:opform} also allows us to differentiate the
solution $u^{(s)}(\bx;k)$ with respect to the wavenumber $k$. The following result gives the boundary value problem satisfied
by the derivative of the wavefield with respect to $k$, see for example \cite{Tataris2025}.

\begin{theorem}
\label{thm:uderiv}
Let $q\in L^\infty(\Omega)$ be a real potential. Then, the solutions
$u^{(s)}(\bx;k)$ of \eqref{eqn:schrodom}--\eqref{eqn:bc} are differentiable
with respect to $k$. For a fixed $k_0\in\R_+$, let
\begin{equation}
w^{(s)}(\bx)
=
\partial_k u^{(s)}(\bx;k_0).
\end{equation}
Then, $w^{(s)}$ is the weak solution of
\begin{equation}
\left[-\Delta+q(\bx)-k_0^2\right]w^{(s)}(\bx)
=
2k_0u^{(s)}(\bx;k_0),
\qquad
\bx\in\Omega,
\qquad
s=1,\ldots,m,
\label{eqn:schrodderiv}
\end{equation}
with boundary condition
\begin{equation}
\left[
\bn(\bx)\cdot\nabla-\imath k_0
\right]
w^{(s)}(\bx)
=
\imath u^{(s)}(\bx;k_0),
\qquad
\bx\in\partial\Omega,
\qquad
s=1,\ldots,m.
\label{eqn:bcderiv}
\end{equation}
\end{theorem}
\subsection{Measurements and the inverse scattering problem}
\label{sec:measisp}
We collect measurements at a finite set of
$n$ distinct sampling wavenumbers
\begin{equation}
0<k_1<k_2<\ldots<k_n.
\end{equation}
At these wavenumbers, we denote the wavefields and the corresponding derivative solutions by
\begin{equation}
u_j^{(s)}(\bx)=u^{(s)}(\bx;k_j),
\
\partial_k u_j^{(s)}(\bx)=\partial_k u^{(s)}(\bx;k_j),
\
j=1,\ldots,n,
\
s=1,\ldots,m.
\label{eqn:usnap}
\end{equation}

The measurements used for our inverse problem are formed by taking
traces of the wavefields on the boundary $\partial\Omega$.
We denote these measurements by
\begin{equation}
\phi_j^{(s)}
=
\left.u_j^{(s)}\right|_{\partial\Omega},
\qquad
\partial_k\phi_j^{(s)}
=
\left.\partial_k u_j^{(s)}\right|_{\partial\Omega},
\qquad
j=1,\ldots,n,
\qquad
s=1,\ldots,m.
\label{eqn:thetasnap}
\end{equation}
Thus, the available data are given by
\begin{equation}
\cD
=
\left\{
\phi_j^{(s)},
\partial_k\phi_j^{(s)}
\right\}_{j=1,\ldots,n;\,s=1,\ldots,m}.
\label{eqn:data}
\end{equation}

We remark that in practice, the derivative data $\partial_k\phi_j^{(s)}$ can be approximated from measurements
of the boundary traces $\left.u^{(s)}(\bx;k)\right|_{\partial\Omega}$ at wavenumbers close to
$k_j$. The derivative is computed by just interpolating the data and then numerically  differentiating them with respect to
$k$.

Access to the traces allows us to construct the receiver responses 
\begin{equation}
\mathbf d_j, \partial_k \mathbf d_j, \mathbf{e}_j \in \C^{m \times m}, \quad j=1,\ldots,n,
\end{equation}
defined as
\begin{align}
[\mathbf d_j]_{rs} & 
= \int_{\partial \Omega} \overline{p_r} u_j^{(s)} d \Sigma, 
\label{eqn:dblocks} \\
[\partial_k \mathbf d_j]_{rs} & 
= \int_{\partial \Omega} \overline{p_r} \partial_k u_j^{(s)} d \Sigma,
\label{eqn:dkdblocks}
\\
[\mathbf e_j]_{rs} & 
= \int_{\partial \Omega} p_r u_j^{(s)} d \Sigma, 
\label{eqn:eblocks} 
\end{align}
with $r,s = 1,\ldots,m$ and $j=1,\ldots,n$. 
We consequently obtain the reciprocity relation
\begin{equation}
\mathbf e_j^T = \mathbf e_j, \quad j = 1,\ldots,n.
\label{eqn:eblocksym}
\end{equation}

We can now state the inverse scattering problem considered in this work.

\medskip
\noindent
\textbf{Inverse scattering problem (ISP).}
Estimate the scattering potential
$q\in L^\infty(\Omega)$
given the data $\cD$ in \eqref{eqn:data}.
\medskip
\subsection{A Lippmann--Schwinger-type integral equation}

Here we introduce a Lippmann--Schwinger-type integral equation
that relates the boundary data to the unknown scattering potential,
similarly as in \cite{Druskin2021,vanLeeuwen_Tataris2023}. We also give a short discussion of the Born approximation at the end.
Let $q_0$ denote a known background potential and let
$u_i^{(r)}(q_0)$ denote the corresponding background solution
at wavenumber $k_i$ for source $r$. We define the unknown contrast as
\begin{align}
    \delta q := q-q_0 \in L^\infty(\Omega).
\end{align}

For a fixed wavenumber $k_i$ and source $s$, we take the complex conjugate of weak formulation \eqref{eqn:weaksom}, and we use the function
\begin{equation}
    v=\overline{u_i^{(r)}(q_0)},
\end{equation}
as a test function, where $u_i^{(r)}(q_0)$ denotes the background wavefield corresponding to the
potential $q_0$. We then obtain
\begin{align}
    \int_\Omega \nabla u_i^{(s)}\cdot\nabla u_i^{(r)}(q_0)\,d\bx
    +\int_\Omega q u_i^{(s)}u_i^{(r)}(q_0)\,d\bx
    -k_i^2\int_\Omega u_i^{(s)}u_i^{(r)}(q_0)\,d\bx
    \nonumber\\
    -\imath k_i\int_{\bd\Omega}u_i^{(s)}u_i^{(r)}(q_0)\,d\Sigma
    =
    \int_{\bd\Omega}p^{(s)}u_i^{(r)}(q_0)\,d\Sigma.
\end{align}

We repeat the same procedure for the background solution $u_i^{(r)}(q_0)$,
using $u_i^{(s)}$ as the corresponding test function. This gives
\begin{align}
    \int_\Omega \nabla u_i^{(r)}(q_0)\cdot\nabla u_i^{(s)}\,d\bx
    +\int_\Omega q_0u_i^{(r)}(q_0)u_i^{(s)}\,d\bx
    -k_i^2\int_\Omega u_i^{(r)}(q_0)u_i^{(s)}\,d\bx
    \nonumber\\
    -\imath k_i\int_{\bd\Omega}u_i^{(r)}(q_0)u_i^{(s)}\,d\Sigma
    =
    \int_{\bd\Omega}p^{(r)}u_i^{(s)}\,d\Sigma.
\end{align}

Subtracting the last two equations we obtain
\begin{align}
    \int_\Omega
    (q-q_0)
    u_i^{(r)}(q_0)u_i^{(s)}
    \,d\bx
    =
    \int_{\bd\Omega}p^{(s)}u_i^{(r)}(q_0)\,d\Sigma
    -
    \int_{\bd\Omega}p^{(r)}u_i^{(s)}\,d\Sigma.
    \label{eq: Druskin's LS}
\end{align}
Using the receiver response matrices defined in \eqref{eqn:eblocks}, we can
rewrite the last equation as
\begin{align}
    \int_\Omega
    (q-q_0)
    u_i^{(r)}(q_0)u_i^{(s)}
    \,d\bx
    =
    [\mathbf e_i(q_0)]_{sr}
    -
    [\mathbf e_i]_{rs}.
\end{align}
Due to the reciprocity of the data (see \eqref{eqn:eblocksym}), the background
receiver response matrix is complex-symmetric, and therefore we arrive at the following Lippmann-Schwinger (type) integral equation
\begin{align}
    \int_\Omega
    (q-q_0)
    u_i^{(r)}(q_0)u_i^{(s)}
    \,d\bx
    =
    [\mathbf e_i(q_0)]_{rs}
    -
    [\mathbf e_i]_{rs}.
    \label{eq:LSdata}
\end{align}

Equation \eqref{eq:LSdata} is linear with respect to the contrast
$q-q_0$ if the internal solutions $u_i^{(s)}$ are known.
However, these solutions depend on the unknown potential $q$
and are not available inside $\Omega$.
\begin{remark}
    As an alternative to this particular Lippmann-Schwinger step one could use a variational type of Lippmann-Schwinger equation to extract the potential, see for example \cite{Tataris2025_variationalLS}. 
\end{remark}
\subsubsection{The Born approximation}
The Born approximation replaces the unknown internal solutions
with the background ones,
\begin{equation}
    u_i^{(s)} \approx u_i^{(s)}(q_0).
\end{equation}
In this way, we obtain a linear integral equation for the contrast,
\begin{align}
    \int_\Omega
    (q-q_0)
    u_i^{(r)}(q_0)u_i^{(s)}(q_0)
    \,d\bx
    &=
    [\mathbf e_i(q_0)]_{rs}
    -
    [\mathbf e_i]_{rs},
    \label{eq:Born_LS}
\end{align}
for $i=1,\ldots,n$ and $r,s=1,\ldots,m$.
This approximation can be sufficiently accurate when the unknown potential
is relatively close to the background one. However, for
high-contrast problems, the difference between the true and
background internal solutions can be large, and the Born
approximation can fail.

In this work we instead approximate the internal solutions
using the data-driven ROM together with background model
information and the block-Lanczos method. These approximate
solutions are then used in the kernel of
\eqref{eq:LSdata} to reconstruct the contrast. Furthermore,
we repeat this procedure iteratively by updating the background
potential and reconstructing new approximations of the internal
solutions at each iteration. We introduce the data-driven ROM
in the following subsections and describe the proposed
reconstruction method in Section \ref{sec: main results}.

\subsection{Projection reduced order model}
\label{sec:projrom}

The numerical approach we propose for the solution of the ISP is based on projection model order
reduction. The first step is to project the operators in \eqref{eqn:op3} onto the reduced order model space
\begin{equation}
\mathcal{X}
:=
\operatorname{span}
\left\{
u_j^{(s)}
\right\}_{j=1,\ldots,n;\,s=1,\ldots,m},
\label{eqn:romspace}
\end{equation}
which is generated by the wavefields defined in \eqref{eqn:usnap}. Here we assume that the solutions are linearly independent.
Consequently, from this Galerkin projection we obtain the ROM matrices
\begin{equation}
\bS,\bM,\bB\in\C^{mn\times mn},
\label{eqn:mat3}
\end{equation}
which we refer to as the stiffness, mass, and boundary matrices, respectively.

Since the wavefields are indexed by both wavenumber and source number, each matrix in
\eqref{eqn:mat3} has a block structure. More precisely, each matrix consists of $n\times n$
blocks of size $m\times m$. For example,
\begin{equation}
\bS=
\begin{bmatrix}
\bs_{11} & \bs_{12} & \ldots & \bs_{1n} \\
\bs_{21} & \bs_{22} & \ldots & \bs_{2n} \\
\vdots & \vdots & \ddots & \vdots \\
\bs_{n1} & \bs_{n2} & \ldots & \bs_{nn}
\end{bmatrix}
\in\C^{mn\times mn},
\label{eqn:mats}
\end{equation}
where
\begin{equation}
\bs_{ij}\in\C^{m\times m},
\qquad
i,j=1,\ldots,n.
\end{equation}
Similarly,
\begin{align}
\bM
&=
\left[\bm_{ij}\right]_{i,j=1,\ldots,n},
\qquad
\bm_{ij}\in\C^{m\times m},
\label{eqn:matm}\\
\bB
&=
\left[\bb_{ij}\right]_{i,j=1,\ldots,n},
\qquad
\bb_{ij}\in\C^{m\times m}.
\label{eqn:matb}
\end{align}
In what follows, we use bold uppercase letters for matrices of size $mn\times mn$ and bold
lowercase letters for their $m\times m$ blocks.

Following the Galerkin formulation, the definitions
\eqref{eqn:ops}--\eqref{eqn:opb} give the entries of these blocks as
\begin{align}
[\bs_{ij}]_{rs}
&=
\left\langle
\cS u_i^{(r)},
u_j^{(s)}
\right\rangle_{H^1(\Omega)^\prime}
\nonumber\\
&=
\int_\Omega
\overline{\nabla u_i^{(r)}}\cdot\nabla u_j^{(s)}
\,d\bx
+
\int_\Omega
q\,\overline{u_i^{(r)}}u_j^{(s)}
\,d\bx,
\label{eqn:sij}\\
[\bm_{ij}]_{rs}
&=
\left\langle
\cM u_i^{(r)},
u_j^{(s)}
\right\rangle_{H^1(\Omega)^\prime}
=
\int_\Omega
\overline{u_i^{(r)}}u_j^{(s)}
\,d\bx,
\label{eqn:mij}\\
[\bb_{ij}]_{rs}
&=
\left\langle
\cB u_i^{(r)},
u_j^{(s)}
\right\rangle_{H^1(\Omega)^\prime}
=
\int_{\partial\Omega}
\overline{u_i^{(r)}}u_j^{(s)}
\,d\Sigma.
\label{eqn:bij}
\end{align}
Here, the block indices $i,j=1,\ldots,n$ correspond to the sampling wavenumbers, while the
indices $r,s=1,\ldots,m$ correspond to the sources.

The definitions \eqref{eqn:sij}--\eqref{eqn:bij} show that since $q$ is real valued,
the matrices
\begin{equation}
\bS, \ 
\bM, \
\bB,
\label{eqn:mat3hermit}
\end{equation}
are Hermitian.
The mass matrix, $\bM,$ is also positive definite thanks to the linear independence assumption of the solutions.
\begin{remark}
    The direct evaluation of \eqref{eqn:sij} and \eqref{eqn:mij} requires knowledge of the wavefields throughout $\Omega$. Such information is not available in the ISP, since in practice only the
boundary data in \eqref{eqn:data} are available. As it has already been observed, the key property of the ROM is that the
stiffness and mass matrices can be recovered from the data $\cD$ alone, see \cite{Tataris2025}.
Since $\bS$, $\bM$, and $\bB$ represent finite-dimensional restrictions of the continuous operators
$\cS$, $\cM$, and $\cB$ on the solution space $\mathcal{X}$, we refer to them as
the reduced order model (ROM) matrices.
\end{remark}
\subsection{Data-driven ROM}
Even though the ROM matrices \eqref{eqn:mat3} are 
defined in terms of the wavefields inside the domain $\Omega$, it is possible to compute them 
in a data-driven way and thus use them for solving the ISP. 

The knowledge of the boundary traces of the wavefields, namely  $\cD$,  allows us first to compute the receiver response blocks, $ \mathbf d_{i}, \bd_k \mathbf d_{i}: \ i=1,...,n.$
For the data-driven computation of the ROM mass and stiffness matrices we also need the boundary matrix and blocks
\begin{equation}
\bB \in \C^{mn \times mn}, \quad \bc_j \in \C^{m \times m}, \quad j=1,\ldots,n,
\end{equation}
with entries
\begin{align}
[\bb_{ij}]_{rs} & 
= \int_{\partial \Omega} \overline{u^{(r)}_i} u^{(s)}_j d\Sigma, 
\label{eqn:bblocks} \\
[\bc_{j}]_{rs} &
=  \int_{\partial \Omega} \left[- \overline{u^{(r)}_j } \partial_k u^{(s)}_j
+ u^{(s)}_j \overline{\partial_k u^{(r)}_j} \right] d\Sigma,
\label{eqn:cblocks}
\end{align}
with $i,j = 1,\ldots,n$, and $r,s = 1,\ldots,m$. Similarly as with the mass and stiffness ROM matrices, 
 the boundary ROM matrix $\bB$ is Hermitian. Also from the definition
\eqref{eqn:cblocks} of the boundary blocks $\bc_j$ we obtain that they are skew-Hermitian
\begin{equation}
\bc_{j}^* = -\bc_{j}, \quad j=1,\ldots,n.
\label{eqn:cblockasym}
\end{equation}

As we shall see, the ROM stiffness and mass matrices, $\bS$ and $\bM$, respectively, are 
determined by the boundary integral quantities \eqref{eqn:dblocks}--\eqref{eqn:dkdblocks} and 
\eqref{eqn:bblocks}--\eqref{eqn:cblocks}. In fact, the whole data set $\cD$ 
is not needed for our approach to solving the ISP. It can be simply replaced by the knowledge of the quantities
\begin{equation}
\bB,\{  \bc_j, \mathbf e_j, \mathbf d_j, \partial_k \mathbf d_j \}_{j=1,\ldots,n}.
\label{eqn:bdryint}
\end{equation} 
\subsubsection{ROM matrices computation}

In this section we provide the formulas used for the data-driven computation of the blocks \eqref{eqn:sij}--\eqref{eqn:mij} 
of the ROM stiffness and mass matrices from the boundary data \eqref{eqn:bdryint} and thus from the integral quantities \eqref{eqn:data}.
We begin with providing the reconstruction formulas for the off-diagonal blocks of the matrices and we continue with the diagonal blocks as the formulas are different.
In short, to obtain the formulas for reconstructing the off-diagonal blocks $[\bm_{ij}]_{rs}$ and $[\bs_{ij}]_{rs}$ of the ROM matrices, we consider the weak formulation of the boundary value problem at $k=k_i$, corresponding to the $r$-th source, and test it with $u_j^{(s)}$. Similarly, we consider the weak formulation at $k=k_j$, corresponding to the $s$-th source, and test it with $u_i^{(r)}$. Combining the resulting identities yields the desired formulas. For the case $i=j$ we simply take the limits in these formulas.

In particular for the stiffness matrix, the off-diagonal blocks $\bs_{ij} \in \C^{m \times m}$, 
\eqref{eqn:sij} are given by
\begin{equation}
\bs_{ij} = 
\frac{k^2_i \mathbf d_{i}^* - k^2_j {\mathbf d_{j}}}{k^2_i - k^2_j}
- \imath \frac{  (k_i k^2_j + k^2_i k_j ) \bb_{ij}}{k^2_j - k^2_i}, \ i,j = 1,\ldots,n,\ i \neq j,
\label{eqn:ddsij}
\end{equation}
and the diagonal blocks $\bs_{ii} \in \C^{m \times m}$,
\eqref{eqn:sij} are given by
\begin{equation}
\bs_{ii}
=
\frac{k_i}{4}\left(\partial_k\mathbf d_i+(\partial_k\mathbf d_i)^*\right)
+\frac{1}{2}\left(\mathbf d_i+\mathbf d_i^*\right)
+\frac{\imath k_i^2}{2}\bc_i, \ i = 1,\ldots,n.
\label{eqn:ddsjj}
\end{equation}

The off-diagonal blocks $\bm_{ij} \in \C^{m \times m}$,  
of the mass matrix \eqref{eqn:mij} are given by
\begin{equation}
\bm_{ij} = \frac{\mathbf d_{i}^* - \mathbf d_{j}}{k^2_i - k^2_j} 
- \imath \frac{\bb_{ij} }{k_j - k_i}, \ i,j = 1,\ldots,n, \ i\neq j,
\label{eqn:ddmij}
\end{equation}
and the diagonal blocks $\bm_{ii} \in \C^{m \times m}$, 
\eqref{eqn:mij} are given by
\begin{equation}
 \bm_{ii} =
\frac{1}{4k_i}
\left(\partial_k\mathbf d_i+(\partial_k\mathbf d_i)^*\right)
+\frac{\imath}{2}\bc_i, \ i = 1,\ldots,n.
\label{eqn:ddmjj}
\end{equation}
For the sake of completeness we include the proofs of all the above formulas in  Appendix \ref{app:proofs}.

\subsubsection{Orthogonal projection ROM via block-Lanczos algorithm}
\label{sec:lanczos}

As we will see later, to reconstruct approximations of the unknown internal solutions, we use an orthonormal basis of the solution space obtained via the block-Lanczos method \cite{Golub1977},  in the same way as done in \cite{Tataris2025}. This allows us to combine background model information with the data-driven ROM to estimate the unknown wavefields.
To do this, we introduce the so-called 
orthogonalized wavefields $v_j^{(s)}$ that form an orthonormal basis for a subspace of the reduced space $\mathcal{X}$:
\begin{equation}
\mathcal{X}_\kappa := \text{span} \left\{v_j^{(s)} \right\}_{ j = 1,...,\kappa; \ s = 1,...,m }, \text{ with } \kappa\leq n,
\label{eqn:vspan}
\end{equation}
where orthonormality is understood as
\begin{equation}
\int_\Omega \overline{v_i^{(r)}} v_j^{(s)} d \bx = \delta_{ij} \delta_{rs}, \quad
i,j = 1,\ldots,\kappa, \quad r,s=1,\ldots,m.
\label{eqn:vorth}
\end{equation}

We are interested in a specific orthonormal basis so that the projection of $\cS$ onto the subspace $\mathcal{X}_\kappa$ in this basis
has the block-tridiagonal form
\begin{equation}
\bT = \begin{bmatrix}
\balpha_1  & \bbeta_2 & \bzero & \hdots & \bzero \\
\bbeta_2^* & \balpha_2 & \bbeta_3 & \ddots & \vdots \\
\bzero & \bbeta_3^* & \ddots & \ddots & \bzero \\
\vdots & \ddots & \ddots & \balpha_{\kappa-1} & \bbeta_\kappa \\
\bzero & \hdots & \bzero & \bbeta_\kappa^* & \balpha_\kappa
\end{bmatrix} \in \C^{m\kappa \times m\kappa},
\end{equation}
with blocks 
$\balpha_i, \bbeta_j \in \C^{m \times m}$ given entrywise by
\begin{align}
[\balpha_{i}]_{rs} & = \left\langle \cS v_i^{(r)}, v_i^{(s)} \right\rangle_{H^1(\Omega)^\prime}  = 
 \int_\Omega \overline{\nabla v^{(r)}_i} \cdot \nabla v^{(s)}_i d\bx 
+ \int_\Omega q \overline{ v^{(r)}_i} v^{(s)}_i d\bx, & i=1,\ldots,\kappa, \\
[\bbeta_{j}]_{rs} & = \left\langle \cS v_{j-1}^{(r)}, v_{j}^{(s)} \right\rangle_{H^1(\Omega)^\prime}  = 
 \int_\Omega \overline{\nabla v^{(r)}_{j-1}} \cdot \nabla v^{(s)}_{j} d\bx 
+ \int_\Omega q \overline{ v^{(r)}_{j-1}} v^{(s)}_{j} d\bx, & j=2,\ldots,\kappa.
\end{align}
Such a basis can be computed by applying $\kappa$ steps of the block-Lanczos process to the matrix
\begin{equation}
\widetilde{\bS} = \bM^{-1/2} \bS \bM^{-1/2} \in \C^{mn \times mn}
\label{eqn:stilde}
\end{equation}
and the starting column-block
\begin{equation}
\tbd = {\bM^{1/2}}
\begin{bmatrix}
{\mathbf d_1}^* \\ { \mathbf d_2}^* \\ \vdots \\ {\mathbf d_n}^*
\end{bmatrix} \in \C^{mn \times m}.
\label{eqn:btilde}
\end{equation}

For noise free data, the ROM matrix $\bM$ is positive-definite as  already mentioned. Therefore there exists 
a unique positive-definite matrix square root $\bM^{1/2} \in \C^{mn \times mn}$. 
The presence of the terms $\bM^{-1/2}$ and $\bM^{1/2}$ in \eqref{eqn:stilde} and \eqref{eqn:btilde},
respectively, enables the use of the regular block-Lanczos process based on the standard 
$\C^{mn}$-inner product. 

Running $\kappa$ steps of the block-Lanczos process returns a block-tridiagonal matrix 
$\bT\in \C^{\kappa m\times \kappa m}$ and a transformation matrix $\bQ_\kappa \in \C^{mn \times m\kappa}$ with orthonormal columns that can be written in block-column form
\begin{equation}
\bQ_\kappa = [\bq_1, \bq_2, \ldots, \bq_{\kappa}], \quad
\bq_j \in \C^{mn \times m}, \quad 
j = 1,\ldots,\kappa,
\label{eq: Qk}
\end{equation}
satisfying
\begin{equation}
\bq_i^* \bq_j = \delta_{ij} \bI_m \in \C^{m \times m}, \quad
i, j = 1,\ldots,\kappa,
\label{eqn:qorth}
\end{equation}
where $\bI_m$ is the $m \times m$ identity matrix. 
The block-Lanczos is a nested process, meaning that running $\widetilde \kappa < \kappa$ steps returns a transformation matrix containing the first $\widetilde \kappa$ block-columns of the bigger matrix $\bQ_{\kappa}$ as
\begin{align}
    \bQ_{\widetilde \kappa}=[\bq_1, \bq_2, \ldots, \bq_{\widetilde \kappa}].
    \label{eq: Q_tildek}
\end{align}
For the case where $\kappa=n$, the matrix $\bQ_n$ is a unitary change of coordinates.
The matrix $\bQ_\kappa$ lets us write
\begin{equation}
\bT = \bQ_\kappa^* \widetilde{\bS} \bQ_\kappa = \bQ_\kappa^* \bM^{-1/2} \bS \bM^{-1/2} \bQ_\kappa.
\label{eqn:tlanczos}
\end{equation}
Relation \eqref{eqn:tlanczos} implies an explicit formula for the orthogonalized wavefields.
We denote
\begin{equation}
\bu_j(\bx) = \left[ u^{(1)}_j(\bx), u^{(2)}_j(\bx), \ldots, u^{(m)}_j(\bx) \right], \quad
\bv_j(\bx) = \left[ v^{(1)}_j(\bx), v^{(2)}_j(\bx), \ldots, v^{(m)}_j(\bx) \right], 
\end{equation}
with $\bu_j, \bv_i: \Omega \to \C^{1 \times m}$, $j = 1,\dots,n$, $i = 1,\dots,\kappa$. We can express the orthogonalized 
wavefields as
\begin{equation}
\left[ \bv_1(\bx) ,\ldots, \bv_\kappa(\bx) \right] = 
\left[ \bu_1(\bx) ,\ldots, \bu_n(\bx) \right] \bM^{-1/2} \bQ_\kappa, \quad
\bx \in \Omega.
\label{eq: interal snaps}
\end{equation}
Observe that \eqref{eqn:mij} can be written as
\begin{equation}
\int_\Omega \bu_i^*(\bx) \bu_j(\bx) d\bx = \bm_{ij}, \quad i,j=1,\ldots,n,
\end{equation}
which in conjunction with \eqref{eqn:qorth} implies
\begin{equation}
\int_\Omega \bv_i^*(\bx) \bv_j(\bx) d\bx = \delta_{ij} \bI_m, \quad i,j=1,\ldots,\kappa,
\end{equation}
which is a matrix form of orthogonality relations \eqref{eqn:vorth}. 

\section{Main Results \label{sec: main results}}

In this section we present the main results of this paper. In particular, we extend the internal solution reconstruction method via the orthogonalization method, first introduced for inverse diffusion problems \cite{Druskin2021} and later used for 1D inverse scattering problems \cite{vanLeeuwen_Tataris2023}.
The inversion procedure is as follows. We first collect the data and recover the data-driven ROM matrices. Then, we work iteratively as follows. Using background model information and the block-Lanczos orthogonalization method, we obtain internal wavefields that are later plugged into the Lippmann--Schwinger-type equation to obtain the unknown contrast. The background model is then updated and the procedure is repeated for a number of times.
In the following subsections we elaborate further on the regularized ROM construction and the reconstruction of the internal solutions. Then we continue with describing the reconstruction of the potential using the estimated internal solutions.

\subsection{Regularized ROM Mass matrix}
In practice, taking the inverse square root of the ROM mass matrix in the block-Lanczos method can be problematic if its spectrum contains small eigenvalues due to noise in the data or if there is some redundancy in the data. For that reason we perform a spectral truncation in the mass matrix.

We first  take the eigen-decomposition of the mass matrix, as
\begin{align}
\bM
=
\mathbf V
\begin{pmatrix}
\lambda_1 & 0 & \cdots & 0\\
0 & \lambda_2 & \cdots & 0\\
\vdots & \vdots & \ddots & \vdots\\
0 & 0 & \cdots & \lambda_{mn}
\end{pmatrix}
\mathbf V^*.
\end{align}
where $ \lambda_1\geq \lambda_2\geq...\geq\lambda_{mn}$.

We truncate the spectrum such that the last kept eigenvalue is a fixed fraction of the largest one. Given a threshold $0<\tau<1$ we keep
\begin{align}
    \rho:=|\{i: \lambda_i\geq \tau \lambda_1\}|,
\end{align}
i.e. $\rho$ is the number of eigenvalues larger or equal than $\tau \lambda_1.$
We then set the regularized ROM mass matrix as
\begin{align}
    \mathbf M_\tau = \mathbf V\begin{pmatrix} \boldsymbol\Lambda_\rho & \mathbf 0 \\ \mathbf 0 & \mathbf 0 \end{pmatrix} \mathbf V^*, \qquad \boldsymbol\Lambda_\rho = \mathrm{diag}(\lambda_1,\dots,\lambda_\rho).
\end{align}
Similarly we define the square root of $\bM_\tau$ as
\begin{align}
    \mathbf M_\tau^{1/2} = \mathbf V\begin{pmatrix} \boldsymbol\Lambda_\rho ^{1/2} & \mathbf 0 \\ \mathbf 0 & \mathbf 0 \end{pmatrix} \mathbf V^*, \qquad \boldsymbol\Lambda_\rho^{1/2} = \mathrm{diag}(\lambda_1^{1/2},\dots,\lambda_\rho^{1/2}),
\end{align}
and the pseudo-inverse of the square root as
\begin{align}
    \mathbf M_\tau^{\dag,1/2} = \mathbf V\begin{pmatrix} \boldsymbol\Lambda_\rho^{-1/2} & \mathbf 0 \\ \mathbf 0 & \mathbf 0 \end{pmatrix} \mathbf V^*, \qquad \boldsymbol\Lambda_\rho^{-1/2} = \mathrm{diag}(\lambda_1^{-1/2},\dots,\lambda_\rho^{-1/2}).
\end{align}
\begin{algorithm}
\caption{Data-driven stiffness and mass matrix computation}
\label{alg:ddrom}
\begin{algorithmic}
\State \textbf{Input:} boundary data 
$\cD = \left\{ \phi_j^{(s)} , \partial_k \phi_j^{(s)}  \right\}_{j=1,\ldots,n; s=1,\ldots,m}$, truncation parameter $0<\tau< 1$.
\State $\bullet$ Compute the blocks
\begin{align}
[\bb_{ij}]_{rs} & 
= \int_{\partial \Omega} \overline{\phi^{(r)}_i} \phi^{(s)}_j d\Sigma, 
\label{eqn:abblocks} \\
[\bc_{j}]_{rs} &
=  \int_{\partial \Omega} \left[ -\overline{\phi^{(r)}_j } \partial_k \phi^{(s)}_j
+ \phi^{(s)}_j \overline{\partial_k \phi^{(r)}_j} \right] d\Sigma,
\label{eqn:acblocks} \\
[\mathbf d_j]_{rs} & 
= \int_{\partial \Omega} p_r \phi_j^{(s)} d \Sigma, 
\label{eqn:adblocks} \\
[\partial_k \mathbf d_j]_{rs} & 
= \int_{\partial \Omega} p_r \partial_k \phi_j^{(s)} d \Sigma,
\label{eqn:adkdblocks}
\end{align}
for $i,j = 1,\ldots,n$, $r,s = 1,\ldots,m$.
\State $\bullet$ Compute the ROM matrices, 
using formulas \eqref{eqn:ddsij}--\eqref{eqn:ddmjj}.
\State $\bullet$ Symmetrize in the Hermitian sense the resulting block matrices and truncate the mass matrix to obtain $
    \bM_{\tau}.$
\State \textbf{Output:}   Truncated mass $\bM_{\tau}$ and  stiffness $\bS$ matrices.
\end{algorithmic}
\end{algorithm}
\subsection{Reconstruction of the internal wavefields}

Here we present our reconstruction method for the internal solutions. We denote the known background potential by $q_0$ (sometimes we will refer to it as simply the background model).
As the true wavefields are unknown inside the volume of $\Omega$, we use the background model to generate approximate internal solutions.

From the data, and using also the truncation parameter $\tau$ we obtain $\bS, \bM_\tau$. We consider thresholds that give $\rho\geq m$ and we run 
\begin{align}
    \kappa_d= \text{floor}(\rho/m) \label{eq: kappad}
\end{align}
steps of the block-Lanczos algorithm as we already described to get the matrix $\bQ_{\kappa_d}\in \C^{mn\times \kappa_dm}$. 
With the truncated mass matrix, the orthogonalized wavefields \eqref{eq: interal snaps} become
\begin{equation}
[\bv_1,\ldots,\bv_\kappa] = [\bu_1,\ldots,\bu_n]\,\bM_\tau^{\dag,1/2}\,\bQ_\kappa, \qquad \kappa\le\kappa_d .
\label{eq: interal snaps tau}
\end{equation}
The $L^2(\Omega)-$projection of any function $w\in L^2(\Omega)$ onto the subspace $\mathcal{X}_\kappa$, $\kappa \leq \kappa_d $ is given as
\begin{align}
    \mathcal P_\kappa w= \sum_{i=1}^\kappa \sum_{s=1}^m \left(\int_\Omega\overline{v_i^{(s)}}w d\bx\right)v_i^{(s)} \in \mathcal X_\kappa.
\end{align}
Now, if we consider the projection of the wavefields onto $\mathcal X_\kappa$ we obtain similarly
\begin{align}
    \mathcal P_\kappa [\mathbf u_1,...,\mathbf u_n]= [\mathbf v_1,...,\mathbf v_\kappa] \mathbf C, \text{ where } \quad
    \mathbf C = \int_\Omega [\mathbf v_1,\ldots,\mathbf v_\kappa]^*\,[\mathbf u_1,\ldots,\mathbf u_n]\, d\bx
    \in \C^{\kappa m \times nm},
\end{align}
is the matrix of the coefficients of the wavefields in the orthonormal basis.
Using \eqref{eq: interal snaps tau} and \eqref{eqn:mij}, we obtain
\begin{align}
    \mathbf C
    = \bQ_\kappa^* \bM_{\tau}^{\dag,1/2} \int_\Omega [\mathbf u_1,\ldots,\mathbf u_n]^*\,[\mathbf u_1,\ldots,\mathbf u_n]\, d\bx
    = \bQ_{\kappa}^* \bM_{\tau}^{\dag,1/2} \bM
    = \bQ_\kappa^* \bM_{\tau}^{1/2},
\end{align}
thus we obtain
\begin{align}
    \mathcal P_\kappa [\mathbf u_1,\ldots,\mathbf u_n]
    = [\mathbf v_1,\ldots,\mathbf v_\kappa]\, \bQ_\kappa^* \bM_{\tau}^{1/2}.
\end{align}
To compute the orthogonalized solutions
$\left[\bv_1,\ldots,\bv_\kappa\right]$, we need the true wavefields, which is practically impossible since in the inverse problem we do not have access to them.
For that reason, we use the known background information as follows.
We generate the background wavefields
\begin{align}
\left[\bu_1(q_0),\ldots,\bu_n(q_0)\right]
\in
(H^1(\Omega))^{nm},
\end{align}
and subsequently the corresponding traces, similarly as in \eqref{eqn:thetasnap},
\begin{align}
\mathcal D_0
:=
\left\{
\phi_j^{(s)}(q_0),
\partial_k\phi_j^{(s)}(q_0)
\right\}.
\end{align}
We input $\cD_0$ to Algorithm~\ref{alg:ddrom} alongside with a chosen value of $0<\tau<1$ to obtain the background stiffness and truncated  mass ROM matrices, namely  $\mathbf S^{(q_0)}$ and 
$\mathbf M^{(q_0)}_\tau$, while requiring that $\tau$ is such that the number of the retained eigenvalues satisfies $\rho_0\geq m$.
We then input the matrix
\begin{equation}
\widetilde{\mathbf S}_0
=
(\bM^{(q_0)}_\tau)^{\dag, 1/2}\,\bS^{(q_0)}\,(\bM^{(q_0)}_\tau)^{\dag, 1/2}, 
\end{equation}
with $(\bM^{(q_0)}_\tau)^{\dag, 1/2}:
=
\mathbf V_0\,
\mathrm{diag}\big(\lambda_1(q_0)^{-1/2},\dots,\lambda_{\rho_0}(q_0)^{-1/2},0,\dots,0\big)\,
\mathbf V_0^*,$
and the starting block
\begin{align}
    \widetilde{\mathbf d}_0
    =
    (\bM_{\tau}^{(q_0)})^{1/2}
    \begin{bmatrix}{\mathbf d_1(q_0)}^*\\ \vdots\\ {\mathbf d_n(q_0)}^*\end{bmatrix}\in\mathbb C^{mn\times m},
\end{align}
with $(\bM_{\tau}^{(q_0)})^{1/2}
    =
    \mathbf V_0\,
    \mathrm{diag}\big(\lambda_1^{1/2}(q_0),\dots,\lambda_{\rho_0}^{1/2}(q_0),0,\dots,0\big)\,
    \mathbf V_0^*,$
to the block-Lanczos algorithm running
\begin{equation}
\kappa_0 =
 \min\big( \kappa_d, \ \text{floor}\ ( \rho_0/m)\big) 
\end{equation}
steps, where $\kappa_d$ as defined above is the number of Lanczos steps of the data-driven ROM and $\rho_0$ is the number of retained eigenvalues of $\bM^{(q_0)}$.
This way we obtain the  transformation matrix $\bQ^{(q_0)}_{\kappa_0}\in \C^{mn\times \kappa_0m} $ with orthonormal columns.
We then obtain the regularized approximation of the orthogonalized background internal solutions
\begin{equation}
\left[\bv_1(q_0),\ldots,\bv_{\kappa_0}(q_0)\right]
=
\left[\bu_1(q_0),\ldots,\bu_n(q_0)\right]
\left(\bM^{(q_0)}_{\tau}\right)^{\dag,1/2}\bQ^{(q_0)}_{\kappa_0}.
\end{equation}
As the true data-driven (regularized) ROM is available, we use the approximation
\begin{equation}
\left[
\bu_1^{\mathrm{ROM}}(\bx),
\ldots,
\bu_n^{\mathrm{ROM}}(\bx)
\right]
:=
\left[
\bv_1(\bx;q_0),
\ldots,
\bv_{\kappa_0}(\bx;q_0)
\right]
\bQ_{\kappa_0}^*\bM_\tau^{1/2},
\quad
\bx\in\Omega,
\end{equation}
using the computed from the data transformation matrix $\bQ_{\kappa_0}$, which essentially consists of the first $\kappa_0$ block columns of $\bQ_{\kappa_d}$, see \eqref{eq: Q_tildek}. We finally approximate
\begin{align}
\mathcal P_{\kappa_0}\left[\bu_1,\ldots,\bu_n\right]
\approx
\left[
\bu_1^{\mathrm{ROM}},
\ldots,
\bu_n^{\mathrm{ROM}}
\right].
\end{align}

\subsection{Reconstruction of the potential using the
ROM approximate internal solutions}

We now use the approximate internal solutions constructed
in the previous subsection to reconstruct the unknown contrast.
Substituting
\begin{equation}
    u_i^{(s)} \approx u_i^{\mathrm{ROM},(s)}
\end{equation}
into the Lippmann-Schwinger equation \eqref{eq:LSdata}, we obtain a linear equation with respect to the contrast $q-q_0$. 
We therefore solve the integral equation 
\begin{align}
    \int_\Omega
    (q-q_0)
    u_i^{(r)}(q_0)
    u_i^{\mathrm{ROM},(s)}
    \,d\bx
    =
    [\mathbf e_i(q_0)]_{rs}
    -
    [\mathbf e_i]_{rs},
    \ 
    i=1,\ldots,n,
    \ 
    r,s=1,\ldots,m,
    \label{eq:ROM_LS}
\end{align}
where the ROM internal solutions are being used to approximate the true kernel of the integral operator.
\subsubsection{Numerical implementation}

Here we show how to discretize the Lippmann-Schwinger equation \eqref{eq:ROM_LS}.

We represent the contrast
in a finite-dimensional basis as
\begin{align}
    q-q_0
    =
    \delta q
    =
    \sum_{a=1}^{N}c_a\psi_a,
\end{align}
where $\{\psi_a\}_{a=1}^N$ are the basis functions used for the reconstruction
of the potential.
For every $i=1,\ldots,n$ and $r,s=1,\ldots,m$, we define the kernel of the Lippmann-Schwinger integral equation as
\begin{equation}
    w_i^{(r,s)}
    :=
    u_i^{(r)}(q_0)
    u_i^{\mathrm{ROM},(s)}.
    \label{eqn:LS kernel}
\end{equation}
We discretize this kernel in some finite element basis
$\{U_h\}_{h=1}^{N_{\mathrm{FEM}}}$ as
\begin{align}
    w_i^{(r,s)}
    =
    \sum_{h=1}^{N_{\mathrm{FEM}}}
    w_h^{(i,r,s)}U_h.
\end{align}
Then the Lippmann-Schwinger equation \eqref{eq:ROM_LS} becomes
\begin{align}
    \sum_{a=1}^{N}
    c_a
    \sum_{h=1}^{N_{\mathrm{FEM}}}
    w_h^{(i,r,s)}
    \int_\Omega \psi_a U_h\,dx
    =
    [\mathbf e_i(q_0)]_{rs}
    -
    [\mathbf e_i]_{rs}.
\end{align}

For every triple $(i,r,s)$, we define the row vector
$K(i,r,s)\in\C^N$ through
\begin{align}
    [K(i,r,s)]_a
    =
    \sum_{h=1}^{N_{\mathrm{FEM}}}
    w_h^{(i,r,s)}
    \int_\Omega \psi_aU_h\,dx,
    \qquad
    a=1,\ldots,N.
\end{align}
Thus we obtain
\begin{align}
     K(i,r,s)\vec c
     =
    [\mathbf e_i(q_0)]_{rs}
    -
    [\mathbf e_i]_{rs}.
\end{align}

Collecting all equations for
$i=1,\ldots,n$ and $r,s=1,\ldots,m$, we obtain the linear system
\begin{align}
    \mathcal K_0\vec c
    =
    \mathbf e(q_0)-\mathbf e,
    \label{eq:linearLSsystem}
\end{align}
where $\mathcal K_0$ contains the rows $K(i,r,s)$ and the right-hand side is
obtained by flattening the corresponding receiver response matrices in the
same order.

The linear system \eqref{eq:linearLSsystem} is ill-conditioned as it results from a Fredholm equation of the first kind, and we therefore solve it using some kind of regularization, in particular total variation (TV) like regularization. Let $\vec c_0\in\mathbb R^N$ be the coefficients of the background, $q_0=\sum_a [c_0]_a\psi_a$ (so $\vec c_0=0$ for $q_0=0$). We compute the real coefficient update
\begin{equation}
\vec c_\lambda=\arg\min_{\vec c\in\mathbb R^N}\Big\{\tfrac12\|\mathcal K_0\vec c-(\mathbf e(q_0)-\mathbf e)\|_2^2+\lambda\,\mathcal R_{\rm TV}(\vec c_0+\vec c)\Big\},
\qquad \mathcal R_{\rm TV}(\vec x)=\sum_i\sqrt{(\mathbf D\vec x)_i^2+\beta},
\label{eq:tikhonov_ls}
\end{equation}
where $\mathbf D$ computes the finite differences of the coefficients on the coefficient grid (both horizontally and vertically), so that $\mathcal R_{\rm TV}$ is a smoothed total variation of $q$; $\beta>0$ is a smoothing constant and $\lambda>0$ is a regularization parameter. The penalty therefore acts on the total potential $q_0+\delta q$ and not only on the update. 
The solution of   \eqref{eq:tikhonov_ls} gives the update
$\delta q$ (contrast), and therefore the updated potential
\begin{equation}
    q_{\mathrm{new}}
    =
    q_0+\delta q.
\end{equation}
The regularization parameter is computed based on the L-curve method and the exact details on that are given in the appendix.
\begin{remark}
    Observe that by replacing the Lippmann--Schwinger kernel \eqref{eqn:LS kernel} with the one corresponding to the background solutions, the same numerical discretization procedure described earlier also applies to the Born method.
\end{remark}
\subsection{Iterative Linearized Reconstruction Algorithm}

The reconstruction procedure we described in the previous subsections can be repeated iteratively.
We start from an initial background potential $q_0$ and a fixed ROM spectral truncation parameter $0<\tau<1$ and use them to construct the approximate internal
wavefields. These wavefields are then used in the Lippmann--Schwinger-type equation
\eqref{eq:ROM_LS} to obtain an update of the potential. We then update the background with the reconstructed potential and we repeat the same procedure a number of times.

More precisely, let $q_\ell \in L^\infty(\Omega)$ denote the current approximation of the potential at iteration
$\ell=0,1,2,\ldots$. We also denote by $\vec c_\ell^{\,\mathrm{tot}}\in\mathbb R^N$ the coefficients of the current potential, i.e.,
\[
q_\ell=\sum_{a=1}^{N}[c_\ell^{\mathrm{tot}}]_a\psi_a.
\]
For $q_0=0$, we have $\vec c_0^{\,\mathrm{tot}}=0$.
For the current background $q_\ell$, we compute the corresponding wavefields
\begin{equation}
\left[
\bu_1(q_\ell),\ldots,\bu_n(q_\ell)
\right]\in (H^1(\Omega))^{nm},
\end{equation}
and the corresponding background data $\cD_\ell$. Using $\cD_\ell$ and the ROM spectral truncation parameter $0<\tau<1$ that  is such that the number of the retained eigenvalues satisfies $\rho_\ell\geq m$, we construct the  background
ROM matrices $\bM^{(q_\ell)}_{\tau}$ and $\bS^{(q_\ell)}$ and apply $\kappa_\ell$ steps of the block-Lanczos procedure to obtain
$\bQ_{\kappa_\ell}^{(q_\ell)}$, with
\begin{equation}
\kappa_\ell =
\min\big( \kappa_d, \ \text{floor}\ ( \rho_\ell/m)\big) ,
\end{equation}
and $\rho_\ell$ is the number of the retained eigenvalues of  $\bM^{(q_\ell)}$.
The corresponding orthogonalized background solutions are then given by
\begin{equation}
\left[
\bv_1(q_\ell),\ldots,\bv_{\kappa_\ell}(q_\ell)
\right]
=
\left[
\bu_1(q_\ell),\ldots,\bu_n(q_\ell)
\right]
\left(\bM^{(q_\ell)}_{\tau}\right)^{\dag,1/2}\bQ^{(q_\ell)}_{\kappa_\ell}.
\end{equation}

As in the previous subsection, these orthogonalized wavefields are combined with the data-driven
ROM obtained from the measured data $\cD$. This way we again construct the approximate internal
wavefields
\begin{equation}
\left[
\bu_1^{\mathrm{ROM},\ell},\ldots,
\bu_n^{\mathrm{ROM},\ell}
\right]
=
\left[
\bv_1(q_\ell),\ldots,\bv_{\kappa_\ell}(q_\ell)
\right]
\bQ_{\kappa_\ell}^*\left(\bM_{\tau}\right)^{1/2}.
\label{eq:iter_rom_fields}
\end{equation}

Notice once again, that the matrices $\bM_{\tau}$ and $\bQ_{\kappa_\ell}$ on the right-hand side of
\eqref{eq:iter_rom_fields} have been computed once in the beginning from the measured data. On the other hand, the background quantities are recomputed after each update of the
potential.

Using the wavefields in \eqref{eq:iter_rom_fields}, we assemble the matrix
$\mathcal K_\ell$ as described in the previous subsection and solve the Lippmann--Schwinger equation
\begin{align}
\mathcal K_{\ell} \vec c_{\ell+1}=\mathbf e(q_\ell)-\mathbf e.
\label{eq:iter_linear_system}
\end{align}
As before, we solve this equation using  TV regularization as described in the previous subsection, where we replace $q_0$ by $q_\ell$ and use the total coefficients $\vec c_\ell^{\,\mathrm{tot}}$, namely

\begin{equation}
\vec c_{\ell+1}=\arg\min_{\vec c\in\mathbb R^N}\Big\{\tfrac12\|\mathcal K_\ell\vec c-(\mathbf e(q_\ell)-\mathbf e)\|_2^2+\lambda_\ell\,\mathcal R_{\rm TV}(\vec c_\ell^
\text{\ tot}+\vec c)\Big\},
\label{eq:tikhonov_ls_step}
\end{equation}
The regularization parameter $\lambda_\ell$ is selected at each iteration using the L-curve method described in Appendix~\ref{Appendix:Lcurve}.

The coefficient vector $\vec c_{\ell+1}$ defines the potential update
\begin{equation}
\delta q_\ell
=
\sum_{a=1}^{N}
[c_{\ell+1}]_a\psi_a.
\end{equation}
We then update the total coefficients as
\begin{equation}
\vec c_{\ell+1}^{\,\mathrm{tot}}
=
\max\left(\vec c_\ell^{\,\mathrm{tot}}+\vec c_{\ell+1},0\right),
\end{equation}
where the maximum is taken componentwise to keep the potential non-negative. The updated potential is given by
\begin{equation}
q_{\ell+1}
=
\sum_{a=1}^{N}
[c_{\ell+1}^{\mathrm{tot}}]_a\psi_a.
\label{eq:q_update}
\end{equation}
The forward problems are solved using $\max(q_\ell,0)$ pointwise.

The same procedure is then repeated using $q_{\ell+1}$ as the new background potential.
We summarize the full iterative reconstruction procedure in Algorithm~\ref{alg:iterative_rom}.

\begin{algorithm}[!tbp]
\caption{Iterative ROM-based reconstruction}
\label{alg:iterative_rom}

\textbf{Input:} measured data $\cD$, initial background potential $q_0$ with coefficients $\vec c_0^{\,\mathrm{tot}}$, ROM spectral truncation parameter $0<\tau<1$, number of iterations $N_{\mathrm{it}}$.

\begin{enumerate}
    \item Use the measured data $\cD$ to compute the data-driven ROM matrices
    $\bM_{\tau}$ and $\bS$ using Algorithm~\ref{alg:ddrom}, compute the block number $\kappa_d$ and apply $\kappa_d$ steps of the block-Lanczos procedure to obtain $\bQ_{\kappa_d}$.

    \item For $\ell=0,\ldots,N_{\mathrm{it}}-1$:
    \begin{enumerate}
        \item Compute the background wavefields
        \[
        \left[
        \bu_1(q_\ell),\ldots,\bu_n(q_\ell)
        \right].
        \]

        \item Compute the corresponding background data $\cD_\ell$ and construct
        the background ROM matrices $\bM_\tau^{(q_\ell)}$ and $\bS^{(q_\ell)}$ together with the block number $\kappa_\ell$.

        \item Apply $\kappa_\ell$ steps of the block-Lanczos procedure to
        \[
        \widetilde{\bS}_{\ell}
        =
        \left(\bM^{(q_\ell)}_{\tau}\right)^{\dag,1/2}
        \bS^{(q_\ell)}
        \left(\bM^{(q_\ell)}_{\tau}\right)^{\dag,1/2}
        \] 

        with the starting block \eqref{eqn:btilde}, where $\bM$ is replaced by $\bM^{(q_\ell)}_{\tau}$ and $\mathbf d_j$ are the data of the background $q_\ell$,
        to obtain $\bQ^{(q_\ell)}_{\kappa_\ell}$.

        \item Compute the orthogonalized background wavefields
        \[
        \left[
        \bv_1(q_\ell),\ldots,\bv_{\kappa_\ell}(q_\ell)
        \right]
        =
        \left[
        \bu_1(q_\ell),\ldots,\bu_n(q_\ell)
        \right]
        \left(\bM^{q_\ell}_\tau\right)^{\dag,1/2}\bQ^{(q_\ell)}_{\kappa_\ell}.
        \]

        \item Reconstruct the approximate internal wavefields
        \[
        \left[
        \bu_1^{\mathrm{ROM},\ell},\ldots,
        \bu_n^{\mathrm{ROM},\ell}
        \right]
        =
        \left[
        \bv_1(q_\ell),\ldots,\bv_{\kappa_\ell}(q_\ell)
        \right]
        \bQ^*_{\kappa_\ell}\bM_\tau^{1/2}.
        \]

        \item Assemble $\mathcal K_\ell$ and solve
        \[
        \mathcal K_\ell\vec c_{\ell+1}
        =
        \mathbf e(q_\ell)-\mathbf e
        \]
        in the TV regularized least square sense 
        as in \eqref{eq:tikhonov_ls_step}
       and the regularization parameter
        $\lambda_\ell$ selected using the L-curve method.

        \item Update the total coefficients
        \[
        \vec c_{\ell+1}^{\,\mathrm{tot}}
        =
        \max\left(\vec c_\ell^{\,\mathrm{tot}}+\vec c_{\ell+1},0\right)
        \]
        and the potential
        \[
        q_{\ell+1}
        =
        \sum_{a=1}^{N}
        [c_{\ell+1}^{\mathrm{tot}}]_a\psi_a.
        \]
    \end{enumerate}

\end{enumerate}

\textbf{Output:} reconstructed potential $q_{N_{\mathrm{it}}}$.

\end{algorithm}

\section{Numerical experiments \label{sec: Numerical exp}}

In this section we present the numerical comparison between the proposed ROM-based iterative Lippmann--Schwinger method and the iterative Born approximation.
For the sake of completeness, the iterative Born approximation is given in Algorithm~\ref{alg:iterative_born}. In short, the only difference between the proposed approach and the iterative Born method is that in Born the unknown internal solutions are replaced directly by the background ones and used in the kernel of the Lippmann--Schwinger equation. After solving the Lippmann--Schwinger equation and reconstructing the contrast, the background is updated, and we again generate updated background solutions. This process is repeated a number of times.

\begin{algorithm}[!tbp]
\caption{Iterative Born reconstruction}
\label{alg:iterative_born}

\textbf{Input:} measured data $\cD$, initial background potential $q_0$ (coefficients $\vec c^{\,\mathrm{tot}}_0$), number of iterations $N_{\mathrm{it}}$.

\begin{enumerate}
    \item For $\ell=0,\ldots,N_{\mathrm{it}}-1$:
    \begin{enumerate}
        \item Compute the background wavefields
        \[
        \left[
        \bu_1(q_\ell),\ldots,\bu_n(q_\ell)
        \right].
        \]

        \item Compute the corresponding background data $\cD_\ell$.

        \item Assemble the Born linearized system $\mathcal K^{\mathrm{Born}}_\ell$ as in \eqref{eq:linearLSsystem}, with the unknown internal solutions replaced by the background wavefields $\mathbf u_j(q_\ell)$, and compute $\vec c_{\ell+1}$ by solving
        \[
        \mathcal K^{\mathrm{Born}}_\ell\vec c_{\ell+1}=\mathbf e(q_\ell)-\mathbf e
        \]
        in the TV regularized least square sense 
        as in \eqref{eq:tikhonov_ls_step}
        and the regularization parameter $\lambda_\ell$ selected by the L-curve criterion.

        \item Update the coefficients and the potential,
        \[
        \vec c^{\,\mathrm{tot}}_{\ell+1}=\max\big(\vec c^{\,\mathrm{tot}}_\ell+\vec c_{\ell+1},\,0\big),
        \qquad
        q_{\ell+1}=\sum_{a=1}^{N}\big[c^{\mathrm{tot}}_{\ell+1}\big]_a\psi_a .
        \]
    \end{enumerate}
\end{enumerate}

\textbf{Output:} reconstructed potential $q_{N_{\mathrm{it}}}$.

\end{algorithm}

\subsection{Numerical setup}
For the numerical solution of the forward boundary value problem and the computation of the Fr\'echet derivative of the wavefields with respect to $k$, we work in Python using the SCIKIT-FEM finite element package with a mesh of size $h>0$.
In all experiments, we use a 2D rectangular domain $\Omega=[0,1]\times[0,1]$. Also, as we said already, at the edges that define the boundary $\bd\Omega$ we impose an impedance boundary condition. The sources are chosen such that they do not overlap on each side of the rectangular boundary. On the top edge of the rectangular boundary the sources have the form
\begin{equation}
p_s^{\text{top}}(\bx) = \left\{
\begin{tabular}{ll}
1, & if $\quad \dfrac{s-1}{m_{\text{top}}} + \delta \leq x_1 \leq \dfrac{s}{m_{\text{top}}} - \delta$, \\
0, & otherwise,
\end{tabular}
\right. \quad s = 1,\ldots,m_{\text{top}},
\label{eqn:srcnum}
\end{equation}
with a gap $\delta>0$,
and similarly we define the sources supported on the bottom, left, and right edges of the rectangular boundary,
\[
\{p^{\text{bottom}}_s\}_{s=1}^{m_{\text{bottom}}},
\quad
\{p^{\text{left}}_s\}_{s=1}^{m_{\text{left}}},
\quad
\{p^{\text{right}}_s\}_{s=1}^{m_{\text{right}}},
\]
with
\[
m=m_{\text{top}}+m_{\text{bottom}}+m_{\text{left}}+m_{\text{right}}.
\]
In the following numerical experiments we use
\[
4=m_{\text{top}}=m_{\text{bottom}}=m_{\text{left}}=m_{\text{right}},
\]
for a total of $m=16$ boundary sources. We represent the unknown potential using $N=256$ Gaussian functions with centers in the rectangle $[0.2,0.8]\times[0.2,0.8]$.
Also, we generate data corresponding to $20$ discrete wavenumbers with
\begin{align}
    28\leq k\leq 56.
\end{align}
In all the following experiments the starting background potential is set as
\begin{align}
    q_0=0.
\end{align}

\subsection{Reconstruction with noise}
For the three numerical examples presented below (a Camembert-type inclusion, an inhomogeneous Camembert-type inclusion \cite{Kadu2018}, and a potential consisting of three inclusions) we work as follows.

We first generate noiseless synthetic data $\cD$ by solving the boundary value problems. We then add noise directly to the measured data $\mathbf d$, $\partial_k\mathbf d$, $\mathbf e$, and a combined block matrix whose off-diagonal elements coincide with $\bB$ and the diagonal with $\mathbf c$, let that be $\mathbf B^\star $ and obtain $\mathbf d^{\text{\scriptsize noisy}}$, $\partial_k\mathbf d^{\text{\scriptsize noisy}}$, $\mathbf e^{\text{\scriptsize noisy}}$,  and $\mathbf B^{\star, \text{noisy}}$ respectively.
In particular, for each of the four data quantities, the noise model used is as follows. For $\bA\in\{\mathbf e, \mathbf d,\partial_k\mathbf d,\bB^\star\}$, we first generate complex Gaussian noise
\begin{equation}
    \mathbf N=\mathbf N_1+\imath\mathbf N_2,
\end{equation}
of the same size as $\bA$, 
where the entries of $\mathbf N_1$ and $\mathbf N_2$ are independent standard normal random variables. We then normalize $\mathbf N$ to have unit Frobenius norm and rescale it with the Frobenius norm of $\bA$, i.e.,
\begin{equation}
    \widetilde{\mathbf N}
    =
    \frac{\|\bA\|_F}{\|\mathbf N\|_F}\mathbf N.
\end{equation}
Finally, the noisy data are given by
\begin{equation}
    \bA^{\text{\scriptsize noisy}}
    =
    \bA+\varepsilon_{\text{\scriptsize noise}}\widetilde{\mathbf N},
\end{equation}
where $\varepsilon_{\text{\scriptsize noise}}$ is the chosen noise level. 

For the numerical examples considered here, we add $5\%$ noise to the data ($\varepsilon_{\text{\scriptsize noise}}=0.05$) and we run six iterations of the proposed ROM-based Lippmann--Schwinger inversion scheme and six iterations of the iterative Born approximation. For both methods, the regularization parameter for the solution of the Lippmann--Schwinger integral equation is selected using the L-curve method, as described in Appendix \ref{Appendix:Lcurve}. The ROM spectral truncation parameter, $\tau$, is selected using a stiffness-based criterion as follows.
We consider a finite set
\begin{equation}
    \mathcal G_\tau
   \subset (0,1).
\end{equation}
For each $\tau\in\mathcal G_\tau$, we run Algorithm~\ref{alg:iterative_rom} and denote the resulting reconstruction by $q_\tau$.
We then solve the forward problem using $q_\tau$ and using the same wavenumbers and sources to construct the corresponding stiffness ROM matrix $\bS(q_\tau)$. We define the functional
\begin{equation}
    J(\tau)
    =
    \frac{
    \left\|
    \bS_{\mathrm{}}-\bS(q_\tau)
    \right\|_F
    }{
    \left\|
    \bS_{\mathrm{}}
    \right\|_F
    },
    \label{eq:mu_misfit}
\end{equation}
where $\bS_{\mathrm{}}$ is the stiffness ROM matrix obtained from the measured data. We then choose the ROM  spectral truncation parameter as
\begin{equation}
    \tau_\star
    =
    \underset{\tau\in\mathcal G_\tau}{\operatorname{argmin}}
    J(\tau).
    \label{eq:tau_selection}
\end{equation}

We also present best case scenarios. In particular we show the reconstruction results obtained when solving the Lippmann--Schwinger equation only once, using the true solutions as kernels. Here, the regularization parameter of the Lippmann--Schwinger equation is selected by minimizing the reconstruction error between the true and the reconstructed potential. This result represents the best-case scenario with respect to both the kernel of the Lippmann--Schwinger equation and the regularization parameter.
Finally, we consider the best-case scenario with respect to regularization for the proposed method and the iterative Born approximation. For the Born case, the Lippmann--Schwinger regularization parameter is selected at each iteration by minimizing the reconstruction error between the true and the recovered potential. Similarly, for the ROM case, for each value of the ROM spectral truncation parameter $\tau$, we select the regularization parameter of the Lippmann--Schwinger equation that gives the smallest reconstruction error over each iteration. We then select the value of $\tau$ that gives the smallest error in the final reconstructed potential.

We use the same reconstruction and regularization procedures for all three presented inclusions.

\subsubsection{Reconstruction results}
\begin{figure}
    \centering
    \includegraphics[width=1\linewidth]{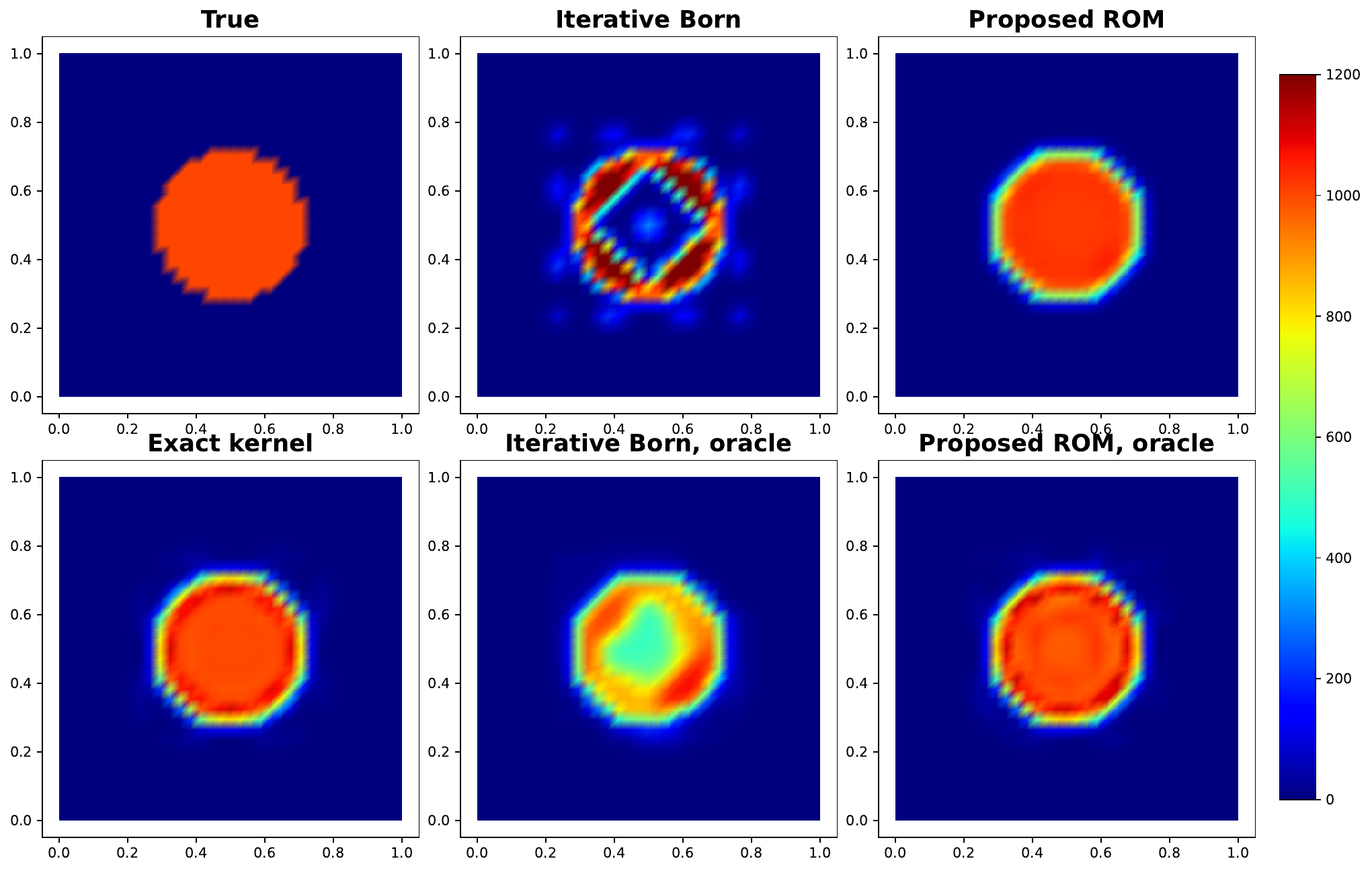}
    \caption{Reconstruction of the Camembert-type inclusion using noisy data. Top row, from left to right: true potential, iterative Born reconstruction after six iterations (L-curve), and proposed ROM reconstruction after six iterations (L-curve and stiffness criterion). Bottom row, from left to right: reconstruction using the true solutions as kernels after one iteration, best-case reconstruction for the iterative Born method after six iterations, and best-case reconstruction for the proposed ROM method after six iterations.}
    \label{fig:camem no noise}
\end{figure}

\begin{figure}
    \centering
    \includegraphics[width=0.75\linewidth]{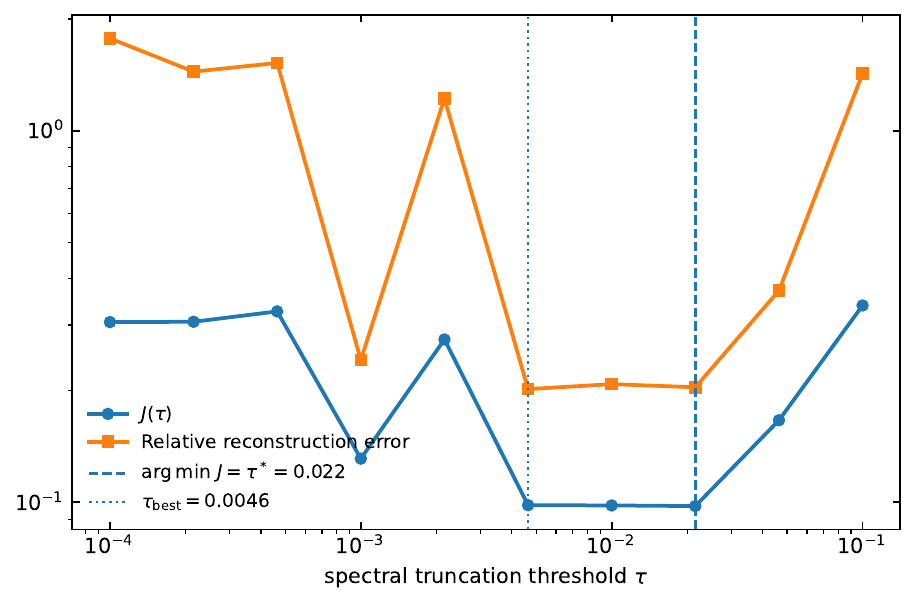}
    \caption{Values of the stiffness criterion functional $J(\tau)$ and of the relative reconstruction error of the potential versus the truncation threshold $\tau$ (log--log scale), for the Camembert example with $5\%$ noise. For each $\tau$, the Lippmann--Schwinger regularization parameter is selected by the L-curve method. The dashed line marks $\tau^\star=\arg\min J$ and the dotted line the $\tau$ minimizing the reconstruction error.}
    \label{fig:camem J-curve}
\end{figure}

For the Camembert-type inclusion, Figure~\ref{fig:camem J-curve} shows the values of the stiffness-based functional together with the relative reconstruction error for different values of the ROM truncation parameter $\tau$. The corresponding reconstruction results are shown in Figure~\ref{fig:camem no noise}.

\begin{figure}
    \centering
    \includegraphics[width=1\linewidth]{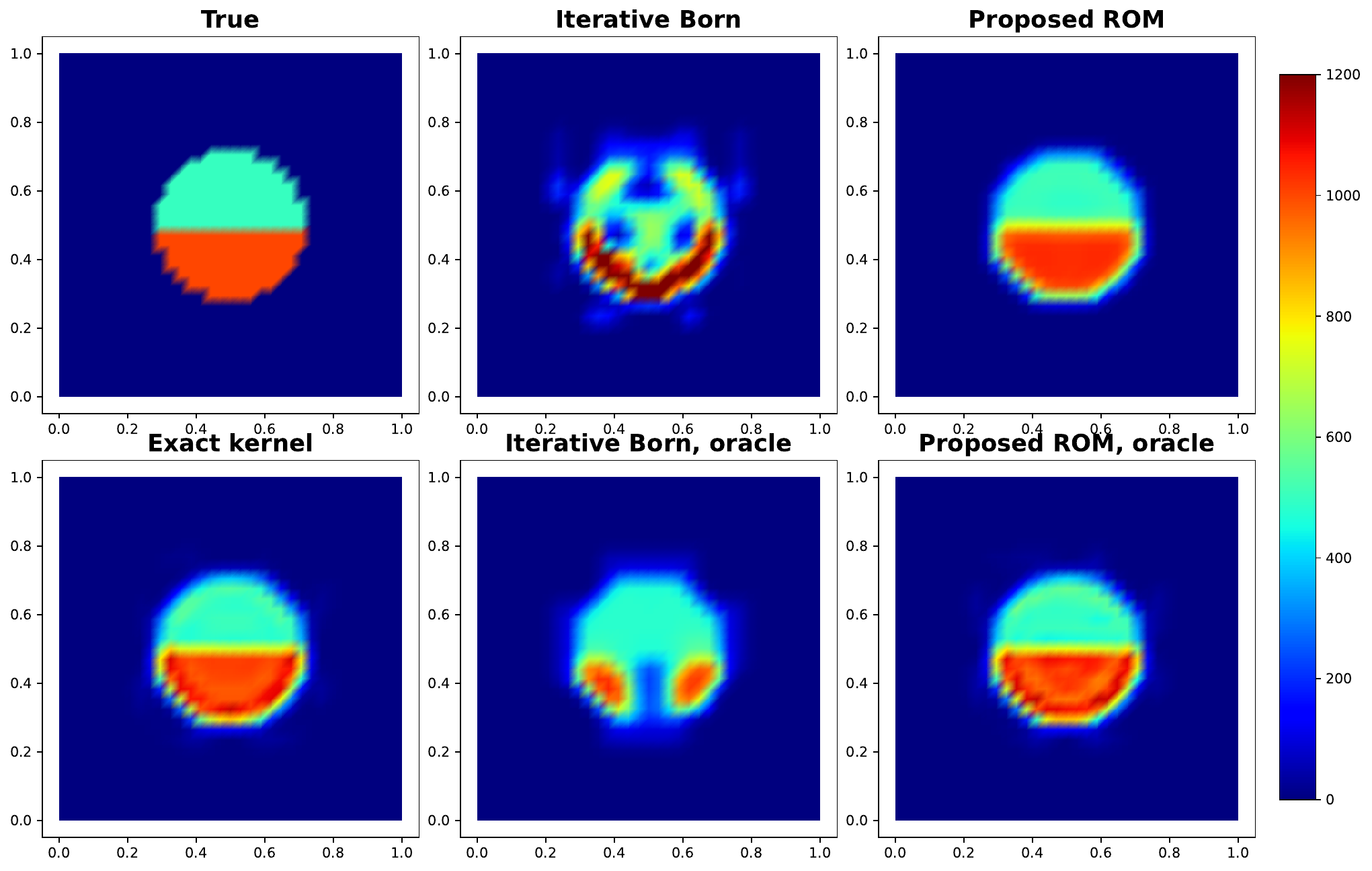}
    \caption{Reconstruction of the inhomogeneous Camembert-type inclusion using noisy data. Top row, from left to right: true potential, iterative Born reconstruction after six iterations (L-curve), and proposed ROM reconstruction after six iterations (L-curve and stiffness criterion). Bottom row, from left to right: reconstruction using the true solutions as kernels after one iteration, best-case reconstruction for the iterative Born method after six iterations, and best-case reconstruction for the proposed ROM method after six iterations.}
    \label{fig:icamem no noise}
\end{figure}

\begin{figure}
    \centering
    \includegraphics[width=0.75\linewidth]{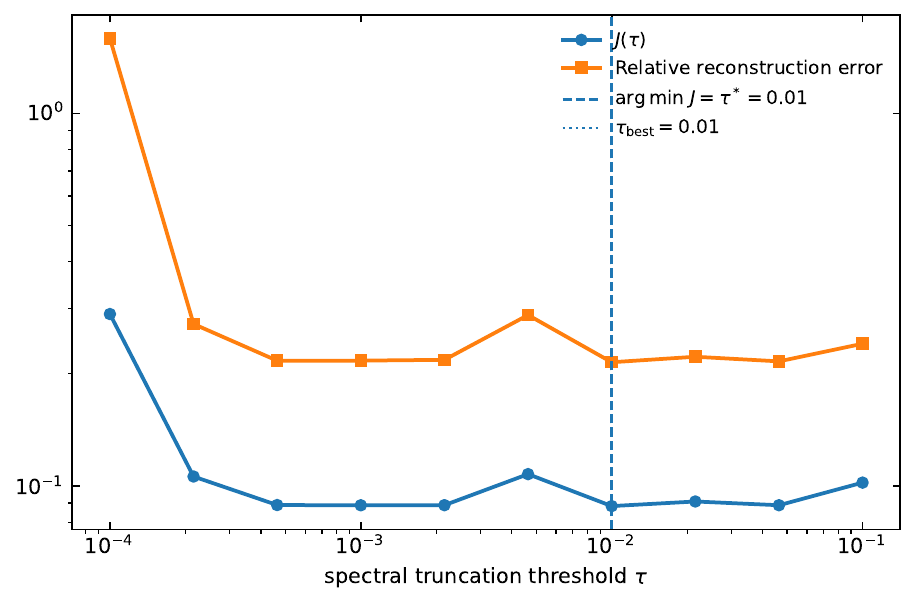}
    \caption{Values of the stiffness criterion functional $J(\tau)$ and of the relative reconstruction error of the potential versus the truncation threshold $\tau$ (log--log scale), for the inhomogeneous Camembert example with $5\%$ noise. For each $\tau$, the Lippmann--Schwinger regularization parameter is selected by the L-curve method. The dashed line marks $\tau^\star=\arg\min J$ and the dotted line the $\tau$ minimizing the reconstruction error.}
    \label{fig:icamem J-curve}
\end{figure}

For the inhomogeneous Camembert-type inclusion, Figure~\ref{fig:icamem J-curve} shows the stiffness-based functional together with the relative reconstruction error for different values of $\tau$. The corresponding reconstruction results are shown in Figure~\ref{fig:icamem no noise}.

\begin{figure}
    \centering
    \includegraphics[width=1\linewidth]{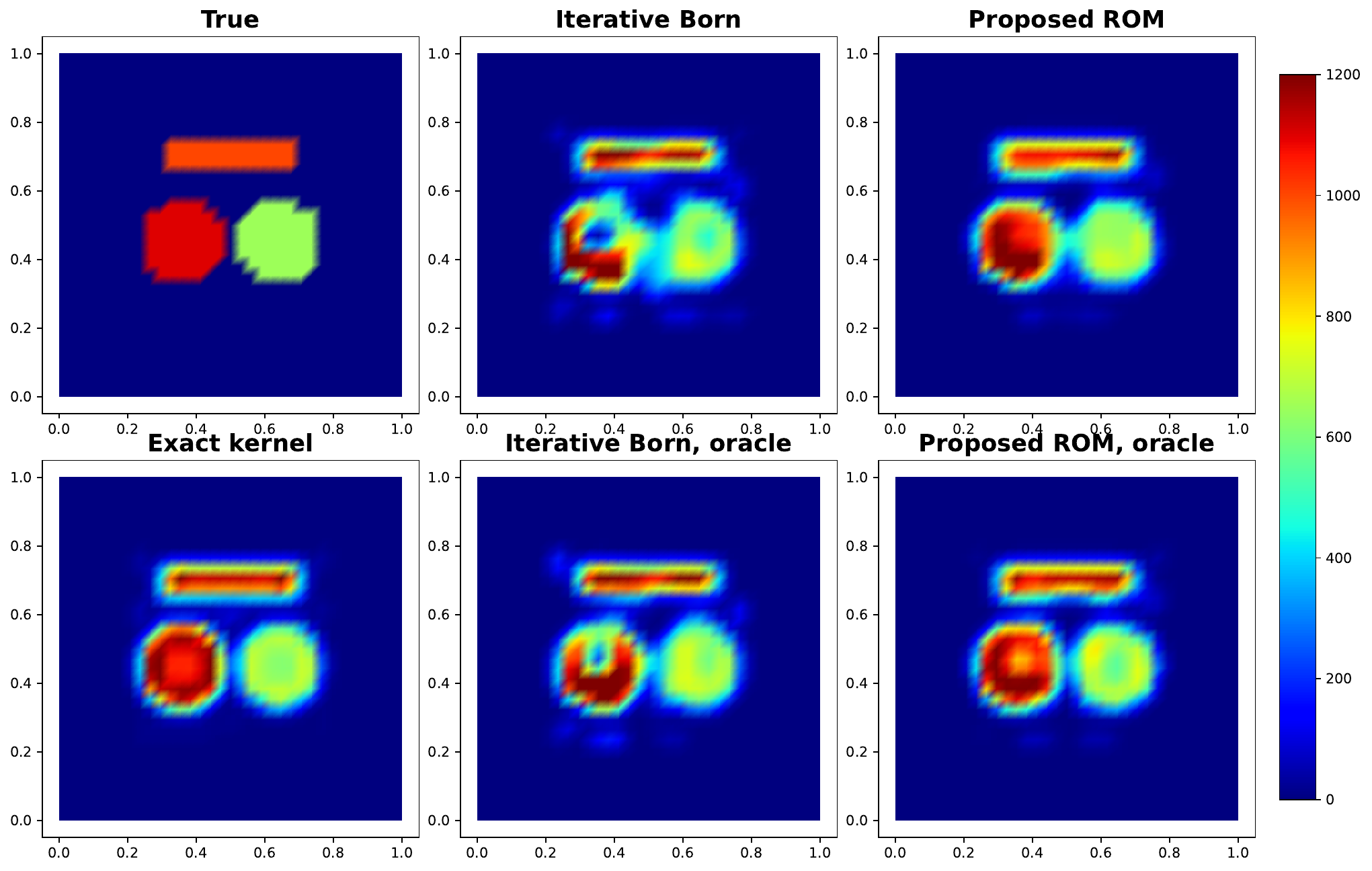}
    \caption{Reconstruction of three inclusions using noisy data. Top row, from left to right: true potential, iterative Born reconstruction after six iterations (L-curve), and proposed ROM reconstruction after six iterations (L-curve and stiffness criterion). Bottom row, from left to right: reconstruction using the true solutions as kernels after one iteration, best-case reconstruction for the iterative Born method after six iterations, and best-case reconstruction for the proposed ROM method after six iterations.}
    \label{fig:three inclusions}
\end{figure}

\begin{figure}
    \centering
    \includegraphics[width=0.75\linewidth]{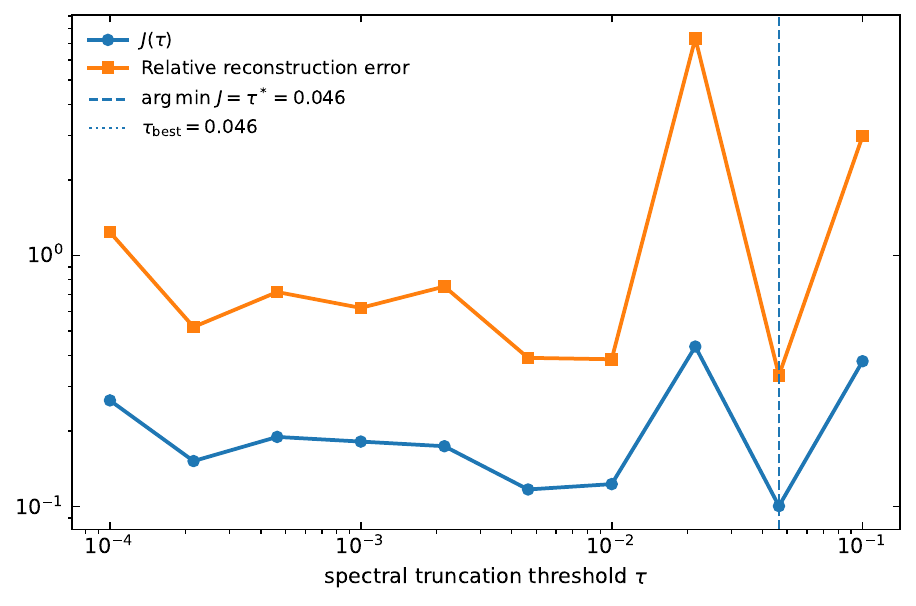}
    \caption{Values of the stiffness criterion functional $J(\tau)$ and of the relative reconstruction error of the potential versus the truncation threshold $\tau$ (log--log scale), for the 3 inclusions example with $5\%$ noise. For each $\tau$, the Lippmann--Schwinger regularization parameter is selected by the L-curve method. The dashed line marks $\tau^\star=\arg\min J$ and the dotted line the $\tau$ minimizing the reconstruction error.}
    \label{fig:three J-curve}
\end{figure}

Finally, we consider a potential consisting of three inclusions. Figure~\ref{fig:three J-curve} shows the stiffness-based functional together with the relative reconstruction error for different values of $\tau$. The corresponding reconstruction results are shown in Figure~\ref{fig:three inclusions}.

For all three examples, the proposed ROM-based method gives better reconstruction results than the iterative Born approximation. In particular, for the Camembert-type inclusions, the Born method fails to capture the interior of the scatterer, while the proposed method succeeds. For the example with three inclusions, the proposed method also gives a better reconstruction of the different scatterers, where we particularly observe that with the ROM method the circular scatterers are separated, while with the Born method they are not.

\subsubsection{Reconstruction statistics}

We also repeat the three numerical experiments using ten different noise realizations. For each realization, we compute the relative reconstruction error after six iterations of both methods. For the proposed ROM-based method, the spectral truncation parameter $\tau$ is selected using the stiffness-based criterion, while for the regularization parameter for the Lippmann-Schwinger equation we use the L-curve for both the ROM and the Born methods. The results are summarized in Table~\ref{tab:reconstruction_stats}.

\begin{table}[ht]
\centering
\caption{Relative reconstruction errors over ten noise realizations ($5\%$ noise), with $\tau$ selected by $J$.}
\label{tab:reconstruction_stats}
\begin{tabular}{llcc}
\hline
Example & Method & Median & Mean $\pm$ std \\
\hline
Camembert
& ROM & 0.203 & $0.206\pm0.009$ \\
& Born & 0.647 & $0.647\pm0.004$ \\
\hline
Inhomogeneous Camembert
& ROM & 0.216 & $0.216\pm<0.001$ \\
& Born & 0.447 & $0.447\pm0.005$ \\
\hline
Three inclusions
& ROM & 0.339 & $0.356\pm0.032$ \\
& Born & 0.464 & $0.464\pm0.006$ \\
\hline
\end{tabular}
\end{table}
For all three examples, the proposed ROM-based method gives smaller mean reconstruction error than the iterative Born method. 
\section{Outlook and conclusion \label{sec: Outlook}}
In this work we introduced an iterative ROM-based method for solving a multidimensional inverse boundary value problem for the Schrödinger equation with impedance boundary conditions. We first construct a regularized data-driven ROM and use the block-Lanczos method together with background model information to reconstruct approximations of the internal solutions. The reconstructed internal solutions are then used in the kernel of a Lippmann–Schwinger-type equation to recover the unknown potential. This procedure is repeated iteratively by updating the background potential and the corresponding internal solutions. Based on our numerical experiments our method outperforms the iterative Born approximation when using noisy data.

There are several research directions for future work. A direction we will investigate in the future is the extension of the method to the Helmholtz equation. In particular, we are interested in the construction of data-driven ROMs for problems with fully Neumann boundary conditions, with applications in non-destructive testing. Another direction is to study the reconstruction of the internal solutions in the context of data assimilation.

Finally, we are interested in combining the ROM approach with neural networks. In particular, we plan to investigate whether the nonlinear correction of the background solutions provided by the block-Lanczos method can be learned from data and used for the reconstruction of the internal solutions.
\appendix

\section{Regularization parameter selection: L-curve method \label{Appendix:Lcurve}}

To select the regularization parameter $\lambda$, we use the L-curve criterion. For each candidate value of $\lambda$, we solve \eqref{eq:tikhonov_ls_step} and compute the residual norm
\begin{equation}
    \xi(\lambda)
    =
    \left\|
    \mathcal K_\ell \vec c_\lambda-
    \left(\mathbf e(q_\ell)-\mathbf e\right)
    \right\|_2
\end{equation}
and the corresponding TV seminorm
\begin{equation}
    \eta(\lambda)
    =
    \left\|
    \mathbf D(\vec c_\ell^{\  \rm tot}+\vec c_\lambda)
    \right\|_1.
\end{equation}
The L-curve is defined by the parametrized curve
\begin{equation}
    \lambda
    \longmapsto
    \left(
    \log\xi(\lambda),
    \log\eta(\lambda)
    \right).
\label{eq:lcurve}
\end{equation}
We choose the regularization parameter as the value of $\lambda$ corresponding to the point of maximum curvature of the L-curve.

The search for $\lambda$ is performed on a logarithmic grid. In our implementation, we introduce the scale
\begin{equation}
    \lambda_0
    =
    \frac{\|\mathcal K_\ell\|_F^2}{\|\mathbf D\|_F^2}
\end{equation}
and consider logarithmically spaced values in the interval
\begin{equation}
    \lambda
    \in
    \left[
    10^{-4}\lambda_0,
    10^4\lambda_0
    \right].
\end{equation}

For each candidate value of $\lambda$, we solve the regularized problem \eqref{eq:tikhonov_ls_step}, evaluate the corresponding residual norm and TV seminorm, and compute the curvature of the resulting discrete L-curve. We then select the value of $\lambda$ corresponding to its maximum curvature. For more details and references on other regularization methods we refer to \cite{Tataris2022} and its appendix.

\section{Proofs}
\label{app:proofs}

\begin{proof}[Proof of formula \ref{eqn:ddmij}]
From the weak form \eqref{eqn:weaksom} with $k=k_i$ we obtain
\begin{align}
    \int_\Omega \overline{\nabla u^{(r)}_i} \cdot \nabla {v} \; d \bx + 
\int_{\Omega} q \overline{u^{(r)}_i} v d \bx - 
k^2_i \int_\Omega \overline{u^{(r)}_i} v d \bx + 
\imath k_i \int_{\partial \Omega} \overline{u^{(r)}_i} v d\Sigma = 
\int_{\partial \Omega} \overline{p_r} v d\Sigma,
\end{align}
for $r = 1,\ldots,m$.
Taking $v=u^{(s)}_j$, $s = 1,\ldots,m$, as a test function for $i \neq j$, we use 
\eqref{eqn:sij}--\eqref{eqn:mij} and \eqref{eqn:bblocks} to get
\begin{align}
[\bs_{ij}]_{rs}-k^2_i  [\bm_{ij}]_{rs}+\imath  k_i [\bb_{ij}]_{rs}= [\mathbf d_j]_{rs}.
\label{eqn:App-romm1}
\end{align}
Similarly, for $k = k_j$ we have
\begin{align}
[\bs_{ji}]_{sr}-k^2_j  [\bm_{ji}]_{sr}+\imath  k_j [\bb_{ji}]_{sr}= [\mathbf d_i]_{sr}.
\label{eqn:App-romm1a}
\end{align}
Taking the complex conjugate of \eqref{eqn:App-romm1a} and using that the ROM matrices are Hermitian gives
\begin{align}
[\bs_{ij}]_{rs}-k^2_j  [\bm_{ij}]_{rs}-\imath  k_j [\bb_{ij}]_{rs}= \overline{[\mathbf d_i]}_{sr}.
\label{eqn:App-romm2}
\end{align}
Subtracting \eqref{eqn:App-romm2} from \eqref{eqn:App-romm1} we obtain
\begin{align}
- k^2_i  [\bm_{ij}]_{rs}+k^2_j  [\bm_{ij}]_{rs}+\imath  k_i [\bb_{ij}]_{rs}+\imath  k_j [\bb_{ij}]_{rs}
= [\mathbf d_j]_{rs}-\overline{[\mathbf d_i]}_{sr},
\end{align}
implying
\begin{align}
(k^2_j - k^2_i) [\bm_{ij}]_{rs} + \imath ( k_i + k_j ) [\bb_{ij}]_{rs} 
= [\mathbf d_j]_{rs} - \overline{[\mathbf d_i]}_{sr}.
\end{align}
Therefore,
\begin{align}
[\bm_{ij}]_{rs} = \frac{\overline{[\mathbf d_{i}]}_{sr} - [\mathbf d_{j}]_{rs}}{k^2_i - k^2_j} 
- \imath \frac{[\bb_{ij}]_{rs} }{k_j - k_i}, \quad r,s=1,...,m, \quad i \neq j.
\label{eqn:mijrs}
\end{align}

Since the Hermitian transpose is exactly
\begin{align}
\overline{[\mathbf d_i]_{sr}}=[\mathbf d_i^*]_{rs},
\end{align}
we obtain
\begin{align}
\bm_{ij}
=
\frac{\mathbf d_i^*-\mathbf d_j}{k_i^2-k_j^2}
-\imath\frac{\bb_{ij}}{k_j-k_i},
\qquad i\neq j.
\end{align}
\end{proof}

\begin{proof}[Proof of formula \ref{eqn:ddmjj}]
For the diagonal blocks of the mass matrix we first write
\begin{align}
\bm_{ii}=\lim_{k_j \to k_i}\frac{\bm_{ij}+\bm_{ji}}{2}.
\label{eqn:miilim}
\end{align}
We also split the blocks of the mass matrix into $\bm_{ij}=\bm_{ij}^{(1)} + \bm_{ij}^{(2)}$, where
\begin{align}
\bm_{ij}^{(1)} = \frac{\mathbf d_{i}^* - \mathbf d_{j}}{k^2_i - k^2_j}, 
\label{eqn:mij1}
\end{align}
and
\begin{align}
\bm_{ij}^{(2)} =  -\imath \frac{\bb_{ij}}{k_j-k_i}.
\label{eqn:mij2}
\end{align}
To take the limit \eqref{eqn:miilim} we first consider the contribution of \eqref{eqn:mij1}. 
We write
\begin{align}
    \left[\bm_{ij}^{(1)} \right]_{rs} + \left[ \bm_{ji}^{(1)} \right]_{rs} & = 
    \frac{{[\mathbf d_{i}]}_{rs}^* - [\mathbf d_{j}]_{rs}}{k^2_i - k^2_j} +  
    \frac{{[\mathbf d_{j}]}_{rs}^* - [\mathbf d_{i}]_{rs}}{k^2_j - k^2_i} \\
    & = 
    \frac{[\mathbf d_{j}]_{rs}-\overline{[\mathbf d_{i}]}_{sr}+\overline{[\mathbf d_{j}]}_{sr} - [\mathbf d_{i}]_{rs}}{k^2_j - k^2_i} \\
 & =  \frac{1}{k_j+k_i}\frac{[\mathbf d_{j}]_{rs}- [\mathbf d_{i}]_{rs}
      +\overline{[\mathbf d_{j}]}_{sr}-\overline{[\mathbf d_{i}]}_{sr} }{k_j - k_i}.
\end{align}
As $k_j\to k_i$, we observe that
\begin{align}
2 \bm_{ii}^{(1)} = 
\frac{1}{2k_i}  \Big( \partial_k \mathbf d_{i} + {\partial_k \mathbf d_{i}}^* \Big), \quad i = 1,\ldots,n.
  \label{eqn:mii1}
\end{align}
For the contribution of \eqref{eqn:mij2} we have
\begin{align}   
\left[\bm_{ij}^{(2)} \right]_{rs} + \left[ \bm_{ji}^{(2)} \right]_{rs}  = 
- \imath \frac{[\bb_{ij}]_{rs}}{k_j-k_i}- \imath \frac{[\bb_{ji}]_{rs}}{k_i-k_j}.
\end{align}
Since $[\bb_{ij}]_{rs}=\int\limits_{\partial \Omega} \overline{u^r(\bx;k_i}){u^s(\bx;k_j )} d\Sigma$, we write 
\begin{align*}
- \left[\bm_{ij}^{(2)} \right]_{rs} - \left[ \bm_{ji}^{(2)} \right]_{rs} = 
   \frac{\imath}{k_j-k_i} \int\limits_{\partial \Omega} \overline{u^r(\bx;k_i)}{u^s(\bx; k_j )}d\Sigma +
   \frac{\imath}{k_i-k_j} \int\limits_{\partial \Omega}\overline{u^r(\bx; k_j)}{u^s(\bx; k_i)}d\Sigma = \\
     =  \frac{\imath}{k_j-k_i} \int\limits_{\partial \Omega}
     \Big( \overline{u^r(\bx;k_i)}\{{u^s(\bx;k_j)}-{u^s(\bx;k_i )}\} 
     - {u^s(\bx;k_i)}\{ \overline{u^r(\bx;k_j)-u^r(\bx;k_i)}\} \Big) d\Sigma.
\end{align*}
As $k_j\to k_i$, we obtain
\begin{align}
    -\lim_{j\to i} 
    \left( \left[\bm_{ij}^{(2)} \right]_{rs} + \left[ \bm_{ji}^{(2)} \right]_{rs} \right)=
    \imath \int_{\partial \Omega}\Big( 
\overline{u^r(\bx;k_i) }{\partial_k u^s(\bx;k_i)}-{u^s(\bx;k_i)} \overline{\partial_k u^r(\bx;k_i)}  \Big)d\Sigma,
\end{align}
hence
\begin{align}
     2 \left[\bm_{ii}^{(2)} \right]_{rs} =  \imath \int_{\partial \Omega}\Big( 
-\overline{u^r(\bx;k_i)) }{\partial_ku^s(\bx;k_i)}+{u^s(\bx;k_i)} \overline{\partial_k u^r(\bx;k_i))}  \Big)d\Sigma,
\end{align}
which gives
\begin{align}
     2 \bm_{ii}^{(2)} = \imath \bc_{i}, \quad i = 1,\ldots,n.
     \label{eqn:mii2}
\end{align}
Combining \eqref{eqn:mii1} and \eqref{eqn:mii2}, we obtain that
\begin{align}
    \bm_{ii} =
\frac{1}{4k_i}
\left(\partial_k\mathbf d_i+(\partial_k\mathbf d_i)^*\right)
+\frac{\imath}{2}\bc_i
\end{align}

\end{proof}
\begin{proof}[Proof of formula \ref{eqn:ddsij}]
We recall from \eqref{eqn:App-romm1} for $i\neq j$ that
\begin{align}
[\bs_{ij}]_{rs}-k^2_i  [\bm_{ij}]_{rs}+\imath  k_i [\bb_{ij}]_{rs}= [\mathbf d_j]_{rs},
\end{align}
which we multiply by $k_j^2$ to obtain
\begin{align}
k^2_j [\bs_{ij}]_{rs}-k^2_j k^2_i  [\bm_{ij}]_{rs}+\imath  k^2_j k_i [\bb_{ij}]_{rs}= k^2_j [\mathbf d_j]_{rs}.
\label{eqn:App-romm3}
\end{align}
Similarly,
\begin{align}
k^2_i [\bs_{ij}]_{rs}-k^2_i k^2_j  [\bm_{ij}]_{rs}-\imath k^2_i k_j [\bb_{ij}]_{rs}= k^2_i \overline{[\mathbf  d_i]}_{sr}.
\label{eqn:App-romm4}
\end{align}
Subtracting \eqref{eqn:App-romm4} from \eqref{eqn:App-romm3} we have
\begin{align}
    k^2_j [\bs_{ij}]_{rs}-k^2_i [\bs_{ij}]_{rs}+\imath  k^2_j k_i [\bb_{ij}]_{rs}+\imath k^2_i k_j [\bb_{ij}]_{rs}= k^2_j [\mathbf d_j]_{rs}- k^2_i \overline{[\mathbf  d_i]}_{sr},
\end{align}
implying
\begin{align}
[\bs_{ij}]_{rs} & = \frac{k^2_j [\mathbf d_j]_{rs}- k^2_i \overline{[\mathbf  d_i]}_{sr}}{k^2_j-k^2_i} 
- \frac{\imath  k^2_j k_i [\bb_{ij}]_{rs}+\imath k^2_i k_j [\bb_{ij}]_{rs}}{k^2_j-k^2_i} \\
& = \frac{ k^2_i {[\mathbf d_i]}_{rs}^*-k^2_j [\mathbf d_j]_{rs}}{k^2_i-k^2_j} 
- \imath\frac{  k^2_j k_i + k^2_i k_j }{k^2_j-k^2_i}[\bb_{ij}]_{rs}, \quad r,s = 1,\ldots,m, \ i \neq j.
\end{align}
\end{proof}
\begin{proof}[Proof of formula \ref{eqn:ddsjj}]
Introducing $\bff_j = k^2_j \mathbf d_j$, $j = 1,\ldots,n$, the entries of the stiffness matrix blocks 
can be written as
\begin{align}
    [\bs_{ij}]_{rs}= \frac{ {[\mathbf \bff_i]}_{rs}^*- [\mathbf \bff_j]_{rs}}{k^2_i-k^2_j}-\imath\frac{k^2_j k_i + k^2_i k_j}{k_i+k_j}\frac{  [\bb_{ij}]_{rs}}{k_j-k_i}, \quad r,s=1,\ldots,m,
\end{align}
for $i \neq j$. 
Similarly as in the proof for the diagonal elements $\bm_{ii}$, we can obtain that
\begin{equation}
\begin{split}
2 [\bs_{ii}]_{rs} = & 
\frac{1}{2k_i}\Big([\partial_k \mathbf  \bff_i]_{rs}+ {[\partial_k \mathbf  \bff_i]}_{rs} ^* \Big) + \\
& \frac{\imath 2k_i^{3}}{2k_i}\int_{\partial \Omega}\Big( 
-\overline{u^r(\bx;k_i) } {\partial_k u^s(\bx;k_i)}+{u^s(\bx;k_i)} \overline{\partial_k u^r(\bx;k_i)}  \Big)d\Sigma,
\end{split}
\end{equation}
hence
\begin{equation}
\begin{split}
2[\bs_{ii}]_{rs}
=&\frac{1}{2k_i}\Big(
k_i^2[\partial_k\mathbf d_i]_{rs}
+2k_i[\mathbf d_i]_{rs}
+k_i^2\overline{[\partial_k\mathbf d_i]_{sr}}
+2k_i\overline{[\mathbf d_i]_{sr}}
\Big)\\
&+\imath k_i^2\int_{\partial\Omega}
\Big(
-\overline{u^r}\partial_k u^s
+u^s\overline{\partial_k u^r}
\Big)d\Sigma.
\end{split}
\end{equation}
for $i = 1,\ldots,n$.
Simplifying and using the definition \eqref{eqn:cblocks} we find
\begin{align}
\bs_{ii}
=
\frac{k_i}{4}\left(\partial_k\mathbf d_i+(\partial_k\mathbf d_i)^*\right)
+\frac{1}{2}\left(\mathbf d_i+\mathbf d_i^*\right)
+\frac{\imath k_i^2}{2}\bc_i,
\quad i=1,\ldots,n.
\end{align}
\end{proof}

\bibliographystyle{siamplain}
\bibliography{bibliography}
\end{document}